\documentclass[11pt,a4paper]{amsart}
\newcommand{\Title}{Intersections of Spin Model Subfactors and Random Walks}%
\newcommand{\ShortTitle}{\Title}%

\newcommand{\AuthorOne}{Keshab Chandra Bakshi}%
\newcommand{\AuthorOneAddr}{%
	Department of Mathematics, Indian Institute of Technology Kanpur, Uttar Pradesh 208 016, India
}%

\newcommand{\AuthorOneEmail}{%
	 bakshi209@gmail.com, keshab@iitk.ac.in
}%

\newcommand{\AuthorTwo}{Indrajit Ghosh}%
\newcommand{\AuthorTwoAddr}{%
	Department of Mathematics, Indian Institute of Technology Kanpur, Uttar Pradesh 208 016, India
}%

\newcommand{\AuthorTwoEmail}{%
	indrajitghosh912@gmail.com, indrajitg@iitk.ac.in
}%

 \newcommand{\AuthorThree}{Sumit Kumar}%
\newcommand{\AuthorThreeAddr}{Department of Mathematics, Indian Institute of Technology Kanpur, Uttar Pradesh 208 016, India
}%
\newcommand{\AuthorThreeEmail}{sumitkumar.sk809@gmail.com, sumitkumar@iitk.ac.in}

\newcommand{\SubjectClassText}{Primary 46L05, 47C15, 47L40; Secondary 46L10}

\newcommand{\Keywords}{Spin Model Subfactor, Hadamard Matrices, Markov Chain, Transition Probability Matrix}

\newcommand{\pdfTitle}{\Title}
\newcommand{\pdfAuthor}{Indrajit Ghosh}
\newcommand{\pdfSubject}{Mathematics, Research paper}
\newcommand{\pdfKeywords}{\Keywords}
\newcommand{\pdfCreator}{TeXlive}
\newcommand{\pdfCreationDate}{\today}
\newcommand{\pdfColorLink}{true}
\newcommand{\pdfLinkColor}{cyan}
\newcommand{\pdfUrlColor}{blue}
\newcommand{\pdfCiteColor}{magenta}
\usepackage[top=0.9in, bottom=1in, left=0.7in, right=0.7in]{geometry}
\usepackage{amsmath, amssymb, amsthm} % amssymb internally loads amsfonts
\usepackage[utf8]{inputenc}
\usepackage[T1]{fontenc}
\usepackage{mathtools}
\usepackage{mathrsfs} % renders \mathscr cmd
\usepackage{xfrac} % renders diagonal frac notation: use \sfrac{}{}
\usepackage{dsfont} % renders '1' for characteristic function...
\usepackage{array}
\usepackage{verbatim}
\usepackage{graphicx}
\usepackage{mdframed}
\usepackage{enumitem} % Give extra customization on top of itemize and enumerate
\usepackage{hyperref}
\hypersetup{
	pdftitle={\pdfTitle},
	pdfauthor={\pdfAuthor},
	pdfsubject={\pdfSubject},
	pdfcreationdate={\pdfCreationDate},
	pdfcreator={\pdfCreator},
	pdfkeywords={\pdfKeywords},
	colorlinks=\pdfColorLink,
	linkcolor={\pdfLinkColor},
	urlcolor=\pdfUrlColor,
	citecolor=\pdfCiteColor,
	pdfpagemode=UseOutlines,
}
\usepackage{tikz-cd} % Online editor: https://tikzcd.yichuanshen.de/
\usepackage{tikz}
\usetikzlibrary{arrows.meta, positioning}
\usepackage{lipsum}
\usetikzlibrary{matrix,arrows}
\usepackage[english]{babel}
\usepackage{lmodern}
\usepackage{bbm} % For typing `set of natural nums`, e.g - \mathbbm{N}
\usepackage[dvipsnames]{xcolor}
\usepackage[most]{tcolorbox}
\usepackage{xparse}

\theoremstyle{plain}
\newtheorem{theorem}{Theorem}[section]
\newtheorem{prop}[theorem]{Proposition}
\newtheorem{lem}[theorem]{Lemma}
\newtheorem{cor}[theorem]{Corollary}
\newtheorem{notation}[theorem]{Notation}

\theoremstyle{definition}
\newtheorem{definition}[theorem]{Definition}

\theoremstyle{remark}
\newtheorem{remark}[theorem]{Remark}

\numberwithin{equation}{section}

\newtheoremstyle{ser}% name
{8pt}% Space above
{8pt}% Space below
{\it}% Body font
{}% Indent amount
{\sf}% Theorem head font
{:}% Punctuation after theorem head
{6mm}% Space after theorem head
{}% Theorem head spec (can be left empty, meaning `normal')

\theoremstyle{ser}

\newtheoremstyle{serr}% name
{8pt}% Space above
{8pt}% Space below
{\normalfont}% Body font
{}% Indent amount
{\sf}% Theorem head font
{.}% Punctuation after theorem head
{6mm}% Space after theorem head
{}% Theorem head spec (can be left empty, meaning `normal')

\theoremstyle{serr}

\theoremstyle{ser}

\theoremstyle{ser}

\newtheoremstyle{collabquestion}
  {8pt}
  {8pt}
  {\normalfont}
  {}
  {\sffamily\bfseries\color{blue!70!black}}
  {.}
  {.5em}
  {}

\theoremstyle{collabquestion}
\newtheorem{qninner}{Question}

\definecolor{indraRed}{rgb}{0.593, 0.183, 0.183}
\definecolor{indraPink}{rgb}{0.858, 0.188, 0.478}
\definecolor{indraBlue}{rgb}{0, 0.199, 0.398}
\definecolor{madridBlue}{rgb}{0.199, 0.199, 0.695}
\definecolor{metropolisThemeColor}{rgb}{0.105, 0.214, 0.234}
\definecolor{metropolisBarColor}{rgb}{0.984, 0.0.515, 0.015}
\definecolor{UBCblue}{rgb}{0.04706, 0.13725, 0.26667} % UBC Blue (primary)
\definecolor{UBCgrey}{rgb}{0.3686, 0.5255, 0.6235} % UBC Grey (secondary)

\makeatletter
\def\mathcolor#1#{\@mathcolor{#1}}
\def\@mathcolor#1#2#3{%
	\protect\leavevmode
	\begingroup
	\color#1{#2}#3%
	\endgroup
}
\makeatother
\makeatletter
\def\ps@headings{\ps@empty
  \def\@evenhead{\normalfont\scriptsize\hfil \leftmark{}{}\hfil}%
  \def\@oddhead{\normalfont\scriptsize\hfil \rightmark{}{}\hfil}%
  \let\@mkboth\markboth
  \def\@evenfoot{\normalfont\scriptsize\hfil\thepage\hfil}%
  \def\@oddfoot{\normalfont\scriptsize\hfil\thepage\hfil}%
}
\makeatother

\makeatletter
\def\author@andify{%
  \nxandlist {\unskip ,\penalty-1 \space\ignorespaces}%
    {\unskip {} \@@and~}%
    {\unskip \penalty-2 \space \@@and~}%
}
\makeatother
\definecolor{indraRed}{rgb}{0.593, 0.183, 0.183}
\definecolor{indraPink}{rgb}{0.858, 0.188, 0.478}
\definecolor{indraBlue}{rgb}{0, 0.199, 0.398}
\definecolor{madridBlue}{rgb}{0.199, 0.199, 0.695}
\definecolor{metropolisThemeColor}{rgb}{0.105, 0.214, 0.234}
\definecolor{metropolisBarColor}{rgb}{0.984, 0.0.515, 0.015}
\definecolor{UBCblue}{rgb}{0.04706, 0.13725, 0.26667} % UBC Blue (primary)
\definecolor{UBCgrey}{rgb}{0.3686, 0.5255, 0.6235} % UBC Grey (secondary)

\newcommand{\spn}{{\operatorname{span}\,}}

\newcommand{\C}{\mathbb{C}}

\newcommand{\N}{\mathbb{N}}
\newcommand{\Q}{\mathbb{Q}}
\newcommand{\Z}{\mathbb{Z}}
\NewDocumentCommand{\mn}{m o}
{
  \mathbb{M}_{#1}\IfValueT{#2}{(#2)}
}

\NewDocumentCommand{\hn}{m o}
{
  \mathbb{H}^u_{#1}\IfValueT{#2}{(#2)}
}

     \newcommand{\sA}{\mathcal A}		
     \newcommand{\sB}{\mathcal B}		
     \newcommand{\sC}{\mathcal C}		
     \newcommand{\sD}{\mathcal D}

     \newcommand{\sG}{\mathcal G}

     \newcommand{\sM}{\mathcal M}		
     \newcommand{\sN}{\mathcal N}		
     		
     \newcommand{\sP}{\mathcal P}		
     		
     		\newcommand{\kR}{\mathscr{R}}

     \newcommand{\sU}{\mathcal U}

\newcommand{\mI}{\mathbb{I}}

\NewDocumentCommand{\nor}{g}
  {\sN\IfValueT{#1}{_{#1}}}

\NewDocumentCommand{\unor}{g}
  {\sU\sN\IfValueT{#1}{_{#1}}}

\NewDocumentCommand{\grnor}{g}
  {\sG\sN\IfValueT{#1}{_{#1}}}

\newcommand{\Deltan}[1][n]{\Delta_{#1}}

\newcommand{\II}{\mathrm{II}}

\newcommand{\bg}{\sim}

\newcommand{\hada}{{\sim_{\mathrm{h}}}}

\NewDocumentCommand{\Sp}{o}{%
  \mathrm{Sp}_{\IfValueTF{#1}{#1}{n}}%
}

\NewDocumentCommand{\gfour}{o}{%
  {\mathsf{G}_{\IfValueTF{#1}{#1}{a}}}%
}

\begin{document}
	
%%%%%%%%%%%%%%%%%%%%%%%%%%%%%%%%%%%%%%%%%%%%%%%%%%%%%%%%%%%%%%%%%%%%%%
        \title[\ShortTitle]{\MakeUppercase\Title}
	\author{\AuthorOne}
	\address[Keshab Chandra Bakshi]{\AuthorOneAddr}
	
	\email{\AuthorOneEmail}

% Author Two
    \author{\AuthorTwo}
	\address[Indrajit Ghosh]{\AuthorTwoAddr}
	\email{\AuthorTwoEmail}

    \author{\AuthorThree}
	\address[Sumit Kumar]{\AuthorThreeAddr}
	\email{\AuthorThreeEmail}

	%    General info
	\date{}
	\subjclass{\SubjectClassText}
	
%%%%%%%%%%%%%%%%%%%%%%%%%%%%%%%%%%%%%%%%%%%%%%%%%%%%%%%%%%%%%%%%%%%%%%
	
	\begin{abstract}
		We study intersections of spin model subfactors of the hyperfinite $\mathrm{II}_1$ factor associated with the canonical one-parameter family of complex Hadamard matrices of order four. Bakshi and Guin established factoriality of these intersections when the difference of the defining parameters is a rational multiple of $\pi$. We settle the remaining case by analysing the finite-dimensional approximations of the intersection and exploiting the asymptotic behaviour of an associated reflected lazy random walk on the nonnegative integers. Consequently, the intersection is always a factor, and its Jones index in the ambient factor is finite if and only if the difference of the defining parameters is a rational multiple of $\pi$.
	\end{abstract}

	\maketitle%
        \thispagestyle{empty}%

    % \tableofcontents

    \section{Introduction}

The study of the relative position of two subfactors of a 
common ambient factor is a natural extension of the classical 
theory of subfactors. With its roots in the work of Jones and 
Ocneanu, this direction of research seeks to understand the 
algebraic and analytic structures arising from the interaction 
of two subfactors, rather than from a single inclusion. Several invariants, including the 
Sano--Watatani angle, the Pimsner--Popa probabilistic constant, the interior angle
and the Connes--St{\o}rmer relative entropy, provide useful 
tools for investigating their relative position. Among the 
fundamental problems in this direction is to understand the 
structure of the intersection of two subfactors (see \cite{BG-2025, BG2025-1}). The present 
article addresses this problem in the setting of $4\times 4$ spin model 
subfactors.

Spin model subfactors, also known as Hadamard subfactors, 
form an important class of subfactors of the hyperfinite 
$\II_1$-factor $\kR$. Introduced by Jones 
\cite{jones-2021} (see also \cite{jones-sunder}), these 
subfactors arise from complex Hadamard matrices and provide 
a particularly concrete setting for investigating the 
interplay between finite-dimensional matrix theory, 
combinatorics, and the theory of subfactors.

Recall that a \emph{complex Hadamard matrix} of order $n$ 
is a matrix $H=(h_{ij})\in \mn{n}$ satisfying
\[
    |h_{ij}|=1 \quad (1\leq i,j\leq n),
    \qquad HH^*=n\mI_n.
\]
The normalized matrix $u=n^{-1/2}H$ is called a 
\emph{Hadamard unitary}. We denote the collection of all 
Hadamard unitaries of order $n$ by $\hn{n}$. Two Hadamard unitaries $u,v\in\hn{n}$ are said to be 
\emph{Hadamard equivalent} if one can be obtained from 
the other by a finite sequence of permutations of rows 
and columns and multiplications of rows and columns by 
scalars of modulus one. Equivalently,
\[
    v=D_1P_1uP_2D_2,
\]
where $D_1,D_2$ are diagonal unitary matrices and 
$P_1,P_2$ are permutation matrices. We denote the 
corresponding equivalence relation on $\hn{n}$ by $\hada$.
A complete classification of $n \times n$ complex Hadamard matrices up to Hadamard equivalence is not yet known in general; a full description of the equivalence classes of Hadamard unitaries is known only for the small dimensions $n = 2, 3, 4, 5$ (see \cite{haagerup1995}). In particular, in order $4$, every Hadamard unitary is Hadamard equivalent to a member of the family
\[
    \gfour[a]=\frac12\begin{pmatrix}1&1&1&1\\1&ie^{ia}&-1&-ie^{ia}\\1&-1&1&-1\\1&-ie^{ia}&-1&ie^{ia}\end{pmatrix},\qquad a\in[0,\pi).
\]
The connection between complex Hadamard matrices and 
subfactor theory is rooted in Popa's pioneering work on 
orthogonal pairs of subalgebras (\cite{popa-1983}). Let $\Deltan$ denote 
the diagonal maximal abelian $*$-subalgebra of $\mn{n}$. 
For every Hadamard unitary $u\in\hn{n}$, the subalgebras 
$\Deltan$ and $u\Deltan u^*$ form an orthogonal pair 
in the sense of Popa \cite{popa-1983}. Consequently, 
one obtains the non-degenerate commuting square
\[
\begin{array}{ccc}
    u\Deltan u^* & \subset & \mn{n}\\[2mm]
    \cup        &         & \cup\\[2mm]
    \C          & \subset & \Deltan,
\end{array}
\]
where all conditional expectations are taken with respect 
to the normalized trace on $\mn{n}$. This is commonly 
referred to as a \emph{spin model commuting square}.
By iterating the Jones basic construction and taking 
the weak operator closures of the resulting increasing 
unions of finite-dimensional algebras, one obtains a 
subfactor
\[
    \kR_u\subseteq \kR,
    \qquad [\kR:\kR_u]=n.
\]

Although spin model commuting squares are among the 
simplest and most explicit examples of finite-dimensional 
non-degenerate commuting squares, the structure of the 
resulting subfactors is remarkably intricate. In 
particular, the determination of their standard 
invariants, principal graphs, and higher relative 
commutants remains largely open. Recently there is a renewed 
interest in the structure of these subfactors. The 
contrast between the simplicity of the initial commuting 
square and the complexity of the resulting standard 
invariant is one of the most fascinating aspects of 
spin model subfactors.

While much of the classical theory concerns the structure 
of an individual spin model subfactor, the study of a 
pair of such subfactors gives rise to a substantially 
different set of problems. Given two Hadamard unitaries 
$u,v\in\hn{n}$, one is naturally led to investigate the 
configuration
\[
\begin{array}{ccc}
    \kR_u & \subset & \kR\\[2mm]
    \cup  &         & \cup\\[2mm]
    \kR_u\cap  \kR_v & \subset & \kR_v.
\end{array}
\]
In particular, it is natural to ask how the algebraic 
and geometric properties of this configuration reflect 
the finite-dimensional data encoded by the pair $(u,v)$.

In \cite{BG2025-1}, Bakshi and Guin initiated a systematic 
investigation of these questions. One of the fundamental 
problems addressed therein was to determine when two 
Hadamard unitaries give rise to the same spin model 
subfactor. To this end, they introduced an equivalence 
relation $\bg$ on $\hn{n}$ and established, in arbitrary 
dimensions, that
\[
    \kR_u=\kR_v
    \quad\Longleftrightarrow\quad
    u\bg v.
\]
It is important to distinguish the equivalence relation 
$\bg$, which characterizes equality of spin model 
subfactors, from the usual Hadamard equivalence relation 
$\hada$. Throughout this article, we shall say that 
the spin model subfactors $\kR_u$ and $\kR_v$ are 
\emph{Hadamard equivalent} (respectively, 
\emph{Hadamard inequivalent}) if their defining Hadamard 
unitaries are Hadamard equivalent (respectively, 
Hadamard inequivalent).

Once the equality problem is understood, a natural 
and considerably more delicate question concerns the 
structure of the intersection of two distinct spin 
model subfactors. More precisely, given 
$u,v\in\hn{n}$, one is led to the following questions:
\begin{enumerate}
    \item[(i)] When is $\kR_u\cap\kR_v$ a factor?

    \item[(ii)] When the intersection is a factor, 
    what is its Jones index inside $\kR$?

    \item[(iii)] To what extent can the structure and 
    the standard invariant of the inclusion
    \[
        \kR_u\cap\kR_v\subseteq\kR
    \]
    be recovered from the pair $(u,v)$?
\end{enumerate}
In the present article, we address questions~(i) and~(ii), whereas question~(iii) will be dealt with elsewhere.

Apart from their intrinsic interest in the theory of 
two subfactors, these questions provide a mechanism 
for constructing and studying subfactors from pairs 
of finite-dimensional unitary matrices. In particular, 
the passage from a single Hadamard matrix to a pair 
of Hadamard matrices reveals structural phenomena 
that are not apparent from the study of the individual 
spin model subfactors.

The factoriality problem was first investigated in 
order $2$ by Bakshi and Guin \cite{BG2025-1}, who 
proved that the intersection of any two spin model 
subfactors arising from $2\times 2$ Hadamard unitaries 
is always a factor. Subsequently, Ghosh and Kumar 
\cite{ghosh-kumar-spin-1} studied the Mashood--Taylor 
distance on the space of $2\times 2$ spin model 
subfactors and discovered a natural topological group 
structure on this space. Further developments concerning 
intersections, relative commutants, and vertex model 
realizations of Hadamard subfactors can be found in 
\cite{BGG-2025,BG-2025}.

The case of Hadamard unitaries of order four is 
particularly significant, since it is the smallest 
order in which there exist infinitely many Hadamard 
equivalence classes. In \cite{BG-2025}, Bakshi and 
Guin investigated the intersections of the spin 
model subfactors associated with the one-parameter 
family $\{\gfour[a]:a\in[0,\pi)\}$. Among other 
things, they established factoriality of
\[
    \kR_{\gfour[a]}\cap\kR_{\gfour[b]}
\]
whenever
\[
    \frac{a-b}{\pi}\in\Q.
\]
Their investigation also yielded a family of subfactors 
of $\kR$ realizing Jones indices in the set
\[
    \{4m:m\geq 2\}.
\]
The factoriality problem in the complementary case, 
namely when $(a-b)/\pi\notin\Q$, was left open in 
\cite{BG-2025}.

The principal objective of the present article is to 
resolve this remaining case. Our first main result 
is the following.

\medskip

\noindent
\textbf{Theorem A.}
\textit{(Theorem \ref{thm:factoriality-infinte-order})}
Let $a,b\in[0,\pi)$ be such that
\[
    \frac{a-b}{\pi}\notin\Q.
\]
Then $\kR_{\gfour[a]}\cap\kR_{\gfour[b]}$ is a factor.

\medskip

Combining Theorem A with the results of Bakshi and Guin \cite{BG-2025}, we obtain the following factoriality theorem.

\medskip
\noindent\textbf{Theorem B.}
\textit{(Theorem \ref{thm:factoriality-4x4})}
Let $a,b\in[0,\pi)$. Then $\kR_{\gfour[a]}\cap\kR_{\gfour[b]}$ is a factor.

\medskip

In particular, the factoriality problem for pairs of 
spin model subfactors associated with the canonical 
one-parameter family of $4\times 4$ complex Hadamard 
matrices is completely resolved.

Having established factoriality, one is naturally led 
to investigate the Jones index of the intersection 
inside the ambient factor. Using the finite-index 
criterion established in 
\cite[Theorem 3.5]{BG-2025}, we obtain the following 
characterization.

\medskip

\noindent
\textbf{Corollary C.}
\textit{(Theorem \ref{prop:index-of-inters})}
Let $a,b\in[0,\pi)$. Then
\[
    [\kR:\kR_{\gfour[a]}\cap\kR_{\gfour[b]}]<\infty
    \quad\Longleftrightarrow\quad
    \frac{a-b}{\pi}\in\Q.
\]

\medskip

Taken together, these results reveal a striking 
dichotomy: although the intersection of the two spin 
model subfactors associated with the canonical 
one-parameter family is always a factor, its Jones 
index inside the ambient factor is finite precisely 
when the difference of the defining parameters is 
a rational multiple of $\pi$. Thus, an arithmetic 
property of the underlying pair of Hadamard matrices 
governs a fundamental operator-algebraic invariant 
of the resulting inclusion.

An interesting feature of our proof is that the trace-preserving conditional expectations between the centers of successive finite-dimensional approximations of the intersection give rise to a stochastic transition operator. In the present setting, this operator corresponds to a reflected lazy random walk on the nonnegative integers. The asymptotic behaviour of its transition probabilities plays a crucial role in establishing factoriality of the intersection.

    % \section{TODOs}
    % \input{sections/todos}
    
    % \section{Preliminaries}
    % \label{sec:prelims}
    % \input{sections/prelims}

   \section{Finite-dimensional approximations and intersections}

The purpose of this section is to introduce the notation and conventions that will be used throughout the paper. We write $\mn{n}$ for the algebra of $n\times n$ complex matrices, and denote by $\sU(\mn{n})$ the unitary group of $\mn{n}$ and the set of all $n\times n$ Hadamard unitaries in $\mn{n}$ by $\hn{n}$. The diagonal masa in $\mn{n}$ is denoted by
\[
\Deltan:= \left\{
\begin{pmatrix}
\lambda_1 & 0 & \cdots & 0 \\
0 & \lambda_2 & \cdots & 0 \\
\vdots & \vdots & \ddots & \vdots \\
0 & 0 & \cdots & \lambda_n
\end{pmatrix}
: \lambda_1,\ldots,\lambda_n \in \C
\right\}.
\]

For matrices $A \in \mn{m \times n}$ and $B \in \mn{l \times k}$, we define their Kronecker product $A\otimes B \in \mn{ml \times nk}$ by
\[
A\otimes B:= [B_{ij}A]_{1\le i\le l,\,1\le j\le k}.
\]
Notice that, for any $A \in \mn{n}$ and $p \in \N$, we have
\[
A\otimes \mI_p
=
\mathrm{diag}(\underbrace{A, \dots, A}_{p\text{ copies}})\in \mn{pn}.
\]
Note that for two $n\times n$ matrices $A, B\in \mn{n}$, their Kronecker product $A\otimes B$ belongs to $\mn{n^2}$. Moreover, the set of such Kronecker products spans the entire algebra $\mn{n^2}$. Thus, throughout this paper, we use the following definition of the tensor product algebra:
\[
\mn{n} \otimes \mn{n}:= \spn \left\{ A\otimes B: A, B \in \mn{n} \right\}=\mn{n^2}.
\]

For a tuple $\Vec{n}=(n_1,\dots,n_l)\in\N^l$, we use the notation
\[
\mn{\Vec{n}}
:=
\bigoplus_{i=1}^l \mn{n_i}.
\]

We begin by recalling some general results on towers of finite von Neumann algebras that will be used throughout this paper, particularly in the study of Spin Model subfactors. Although the following result is known, we provide a complete proof for the sake of completeness.

\begin{lem}\label{lem:commuting_square_limit}
Let $(\sM,\tau)$ be a finite von Neumann algebra with a faithful normal tracial
state $\tau$, and let $\sN_1\subseteq \sN_2\subseteq\cdots\subseteq \sM$ and
$\sP_1\subseteq \sP_2\subseteq\cdots\subseteq \sM$ be increasing sequences of von
Neumann subalgebras such that, for every $k\ge 1$,
\begin{enumerate}
  \item[(1)] $\sN_k\subseteq \sP_k$, and
  \item[(2)] the square
  $\begin{array}{ccc} \sN_{k+1}&\subseteq&\sP_{k+1}\\ \cup&&\cup\\ \sN_k&\subseteq&\sP_k\end{array}$
  is a commuting square, i.e.,
  \[
     E_{\sP_k}E_{\sN_{k+1}} \;=\; E_{\sN_{k+1}}E_{\sP_k} \;=\; E_{\sN_k}.
  \]
\end{enumerate}
Put $\sN:=\overline{\big(\bigcup_{k\ge 1} \sN_k\big)}^{w.o.t.}$ and $\sP:=\overline{\big(\bigcup_{k\ge 1} \sP_k\big)}^{w.o.t.}$. Then
$\sN\subseteq \sP$, and for every $k\ge 1$ the square
$$\begin{array}{ccc} \sN&\subseteq&\sP\\ \cup&&\cup\\ \sN_k&\subseteq&\sP_k\end{array}$$
is commuting, i.e.,
$E_{\sP_k}E_{\sN} \;=\; E_{\sN}E_{\sP_k}\;=\;E_{\sN_k}.$
\end{lem}
\begin{proof}
For every $k \ge 1$, we have $\sN_k \subseteq \sP_k \subseteq \sP$, so $\bigcup_{k\ge 1} \sN_k \subseteq \sP$. Since $\sP$ is a von Neumann subalgebra of $\sM$, taking the w.o.t. closure yields
\[
\sN = \overline{\big(\bigcup_{k\ge 1} \sN_k\big)}^{w.o.t.} \subseteq \overline{\sP}^{w.o.t.} = \sP.
\]

Fix $k \ge 1$. We first prove by induction on $m \ge k$ that
\[
E_{\sP_k} E_{\sN_m} = E_{\sN_m} E_{\sP_k} = E_{\sN_k}.
\]
For $m = k$, the identities hold since $\sN_k \subseteq \sP_k$. Suppose the claim holds for some $m \ge k$. Since $\sP_k \subseteq \sP_m$, we have $E_{\sP_k} E_{\sP_m} = E_{\sP_m} E_{\sP_k} = E_{\sP_k}$. Using the commuting square assumption $E_{\sP_m} E_{\sN_{m+1}} = E_{\sN_{m+1}} E_{\sP_m} = E_{\sN_m}$ together with the induction hypothesis, we obtain
\[
E_{\sP_k} E_{\sN_{m+1}} = E_{\sP_k} E_{\sP_m} E_{\sN_{m+1}} = E_{\sP_k} E_{\sN_m} = E_{\sN_k}
\]
and
\[
E_{\sN_{m+1}} E_{\sP_k} = E_{\sN_{m+1}} E_{\sP_m} E_{\sP_k} = E_{\sN_m} E_{\sP_k} = E_{\sN_k}.
\]
Thus the identities hold for all $m \ge k$ by induction.

Since $\{\sN_m\}_{m\ge 1}$ is an increasing sequence of von Neumann subalgebras generating $\sN$, the corresponding orthogonal projections on $L^2(\sM,\tau)$ converge strongly to the orthogonal projection onto $L^2(\sN,\tau)$. Hence, for every $y \in \sM$,
\[
\lim_{m\to\infty} \|E_{\sN_m}(y) - E_\sN(y)\|_2 = 0.
\]
Fix $x \in \sM$. For any $m \ge k$, using $E_{\sP_k} E_{\sN_m}(x) = E_{\sN_k}(x)$ and the $\|\cdot\|_2$-contractivity of $E_{\sP_k}$, we have
\[
\|E_{\sP_k}(E_\sN(x)) - E_{\sN_k}(x)\|_2 = \|E_{\sP_k}(E_\sN(x) - E_{\sN_m}(x))\|_2 \le \|E_\sN(x) - E_{\sN_m}(x)\|_2.
\]
Taking the limit as $m \to \infty$ gives $\|E_{\sP_k}(E_\sN(x)) - E_{\sN_k}(x)\|_2 = 0$, and the faithfulness of $\tau$ yields $E_{\sP_k}(E_\sN(x)) = E_{\sN_k}(x)$. Similarly, applying the $\|\cdot\|_2$-convergence of $E_{\sN_m}$ to $y = E_{\sP_k}(x) \in \sM$ and using $E_{\sN_m}(E_{\sP_k}(x)) = E_{\sN_k}(x)$ for all $m \ge k$, we find
\[
\|E_\sN(E_{\sP_k}(x)) - E_{\sN_k}(x)\|_2 = \lim_{m\to\infty} \|E_{\sN_m}(E_{\sP_k}(x)) - E_{\sN_k}(x)\|_2 = 0.
\]
By the faithfulness of $\tau$, we obtain $E_\sN(E_{\sP_k}(x)) = E_{\sN_k}(x)$. Since $x \in \sM$ was arbitrary, $E_{\sP_k} E_\sN = E_\sN E_{\sP_k} = E_{\sN_k}$ for every $k \ge 1$.
\end{proof}

\begin{prop}\label{prop:intersection_commuting_squares}
Let $(\mathcal{M}, \tau)$ be a tracial von Neumann algebra with a faithful normal tracial state $\tau$. Let $\{\mathcal{A}_n\}_{n\geq 1}$, $\{\mathcal{P}_n\}_{n\geq 1}$, and $\{\mathcal{Q}_n\}_{n\geq 1}$ be increasing sequences of unital von Neumann subalgebras of $\mathcal{M}$ such that $\mathcal{P}_n \subseteq \mathcal{A}_n$ and $\mathcal{Q}_n \subseteq \mathcal{A}_n$ for all $n \geq 1$. Suppose that for every $n \geq 1$, the quadruples
\[
\begin{matrix} \mathcal{P}_{n+1} & \subset & \mathcal{A}_{n+1} \\ \cup & & \cup \\ \mathcal{P}_n & \subset & \mathcal{A}_n \end{matrix} \qquad \text{and} \qquad \begin{matrix} \mathcal{Q}_{n+1} & \subset & \mathcal{A}_{n+1} \\ \cup & & \cup \\ \mathcal{Q}_n & \subset & \mathcal{A}_n \end{matrix}
\]
are commuting squares. Let $\mathcal{P} := \overline{\big(\bigcup_{n\geq 1} \mathcal{P}_n\big)}^{w.o.t.}$ and $\mathcal{Q} := \overline{\big(\bigcup_{n\geq 1} \mathcal{Q}_n\big)}^{w.o.t.}$ denote the von Neumann subalgebras they generate. Then
\[
\mathcal{P} \cap \mathcal{Q} = \overline{\left(\bigcup_{n\geq 1} (\mathcal{P}_n \cap \mathcal{Q}_n)\right)}^{w.o.t.}.
\]
\end{prop}
\begin{proof}
Set $\mathcal{S} := \overline{\left(\bigcup_{n\geq 1} (\mathcal{P}_n \cap \mathcal{Q}_n)\right)}^{w.o.t.}$ and $\mathcal{A} := \overline{\left(\bigcup_{n\geq 1} \mathcal{A}_n\right)}^{w.o.t.}$.

For every $n \geq 1$, we have $\mathcal{P}_n \subseteq \mathcal{P}$ and $\mathcal{Q}_n \subseteq \mathcal{Q}$, so $\mathcal{P}_n \cap \mathcal{Q}_n \subseteq \mathcal{P} \cap \mathcal{Q}$. Thus $\bigcup_{n\geq 1} (\mathcal{P}_n \cap \mathcal{Q}_n) \subseteq \mathcal{P} \cap \mathcal{Q}$. Since $\mathcal{P} \cap \mathcal{Q}$ is a von Neumann subalgebra of $\mathcal{M}$, taking the closure in w.o.t. yields
\[
\mathcal{S} \subseteq \mathcal{P} \cap \mathcal{Q}.
\]

To prove the reverse inclusion, we apply Lemma~\ref{lem:commuting_square_limit} to the pair of increasing sequences $\{\mathcal{P}_n\}_{n\geq 1}$ and $\{\mathcal{A}_n\}_{n\geq 1}$, and respectively to $\{\mathcal{Q}_n\}_{n\geq 1}$ and $\{\mathcal{A}_n\}_{n\geq 1}$. By Lemma~\ref{lem:commuting_square_limit}, we have $\mathcal{P} \subseteq \mathcal{A}$ and $\mathcal{Q} \subseteq \mathcal{A}$, and for every $n \geq 1$ the squares
\[
\begin{matrix} \mathcal{P} & \subseteq & \mathcal{A} \\ \cup & & \cup \\ \mathcal{P}_n & \subseteq & \mathcal{A}_n \end{matrix} \qquad \text{and} \qquad \begin{matrix} \mathcal{Q} & \subseteq & \mathcal{A} \\ \cup & & \cup \\ \mathcal{Q}_n & \subseteq & \mathcal{A}_n \end{matrix}
\]
are commuting squares. In particular, for all $n \geq 1$,
\[
E_{\mathcal{A}_n} E_{\mathcal{P}} = E_{\mathcal{P}_n} \qquad \text{and} \qquad E_{\mathcal{A}_n} E_{\mathcal{Q}} = E_{\mathcal{Q}_n}.
\]

Now let $x \in \mathcal{P} \cap \mathcal{Q}$. Since $x \in \mathcal{P}$ and $x \in \mathcal{Q}$, we have $E_{\mathcal{P}}(x) = x$ and $E_{\mathcal{Q}}(x) = x$. Therefore, for every $n \geq 1$,
\[
E_{\mathcal{A}_n}(x) = E_{\mathcal{A}_n}(E_{\mathcal{P}}(x)) = E_{\mathcal{P}_n}(x) \in \mathcal{P}_n
\]
and
\[
E_{\mathcal{A}_n}(x) = E_{\mathcal{A}_n}(E_{\mathcal{Q}}(x)) = E_{\mathcal{Q}_n}(x) \in \mathcal{Q}_n.
\]
Hence, for every $n \geq 1$,
\[
E_{\mathcal{A}_n}(x) \in \mathcal{P}_n \cap \mathcal{Q}_n \subseteq \mathcal{S},
\]
so that $E_{\mathcal{S}}(E_{\mathcal{A}_n}(x)) = E_{\mathcal{A}_n}(x)$.

Finally, since $x \in \mathcal{P} \cap \mathcal{Q} \subseteq \mathcal{A}$ and $\{\mathcal{A}_n\}_{n\geq 1}$ is an increasing sequence of von Neumann subalgebras generating $\mathcal{A}$, we have $\|E_{\mathcal{A}_n}(x) - E_{\mathcal{A}}(x)\|_2 = \|E_{\mathcal{A}_n}(x) - x\|_2 \to 0$ as $n \to \infty$. By the $\|\cdot\|_2$-contractivity of $E_{\mathcal{S}}$, it follows that
\[
\|E_{\mathcal{S}}(x) - x\|_2 \leq \|E_{\mathcal{S}}(x- E_{\mathcal{A}_n}(x))\|_2 + \|E_{\mathcal{S}}(E_{\mathcal{A}_n}(x))- x\|_2 \leq 2 \|x- E_{\mathcal{A}_n}(x)\|_2 \to 0
\]
as $n \to \infty$.
Since $\tau$ is faithful, $E_{\mathcal{S}}(x) = x$, which implies $x \in \mathcal{S}$. Thus $\mathcal{P} \cap \mathcal{Q} \subseteq \mathcal{S}$, and the desired equality follows.
\end{proof}

A complex \emph{Hadamard matrix} is a matrix $H\in \mn{n}$ whose entries all have absolute value $1$ and whose rows are mutually orthogonal. A general classification of complex Hadamard matrices is not currently available. A catalogue of most of the known complex Hadamard matrices can be found in \cite{woj-karol-2005}. Complete classifications are known for $n\leq 5$ \cite{haagerup1995} and for self-adjoint Hadamard matrices of order $6$ (\cite{MR2398121}).

We say that a matrix $W\in \mn{n}$ is a \emph{Hadamard unitary} if $W=\frac{1}{\sqrt{n}}H$ for some Hadamard matrix $H\in \mn{n}$. It is straightforward to verify that $u\in \mn{n}$ is a Hadamard unitary if and only if $u$ is unitary and
\[
|u_{ij}|=\frac{1}{\sqrt{n}},\qquad i,j=1,2,\dots,n,
\]
see \cite[Proposition 3.10]{ghoshkumar-kk2026}. Throughout this article, we denote by $\hn{n}$ the set of all Hadamard unitaries in $\mn{n}$, where $n\geq 2$.

\begin{definition}[Hadamard Equivalence]
    Two Hadamard unitaries $u,v\in\hn{n}$ are said to be \emph{Hadamard equivalent}, denoted by $u\hada v$, if there exist diagonal unitaries $D_1,D_2\in\mn{n}$ and permutation matrices $P_1,P_2\in\mn{n}$ such that
    \[
        v=D_1P_1uP_2D_2.
    \]
\end{definition}

\begin{definition}[Bakshi--Guin Equivalence, {\cite[\S~4]{BG2025-1}}]\label{def:bakshi-guin-eq-relation}
    Two Hadamard unitaries $u,v\in\hn{n}$ are said to be \emph{equivalent in the sense of Bakshi and Guin}, denoted by $u\bg v$, if there exist a permutation matrix $P$ and a diagonal unitary matrix $D$ such that
    \[
        v=uPD.
    \]
\end{definition}

Let $u, v$ be two $n\times n$ Hadamard unitaries in $\mn{n}$. Suppose that for every $k\geq 1$, $\sA_{k}:= \mn{n}^{\otimes k}\otimes \Delta_{n}$, $\sB_{k}^{u}:= \operatorname{Ad}_{u_{2k-1}}(\mn{n}^{\otimes k})$, $\sB_{k}^{v}:= \operatorname{Ad}_{v_{2k-1}}(\mn{n}^{\otimes k})$, and $\sC_{k}:= \sB_{k}^u \cap \sB_{k}^{v}$. Furthermore, let $\kR= \overline{\left(\bigcup_{k\geq 1} \sA_{k}\right)}^{w.o.t.}$, $\kR_{u}= \overline{\left(\bigcup_{k\geq 1} \sB_{k}^{u}\right)}^{w.o.t}$, and $\kR_{v}= \overline{\left(\bigcup_{k\geq 1} \sB_{k}^{v}\right)}^{w.o.t.}$.

\begin{cor}\label{cor:increasing-intersection}
Let $u, v$ be two $n\times n$ Hadamard unitaries in $\mn{n}$. Then $\kR_{u} \cap \kR_{v} = \left(\bigcup_{k\geq 1} \sC_{k} \right)''$.
\end{cor}
\begin{proof}
  Since for every $k\geq 1$, the quadruples
  \[
\begin{matrix} \sB_{k+1}^{u} & \subset & \sA_{k+1} \\ \cup & & \cup \\ \sB_{k}^{u} & \subset & \sA_{k} \end{matrix} \qquad \text{and} \qquad \begin{matrix} \sB_{k+1}^{v} & \subset & \sA_{k+1} \\ \cup & & \cup \\ \sB_{k}^{v} & \subset & \sA_{k}\end{matrix}
\]
are commuting squares. Then the proof directly follows from the Proposition \ref{prop:intersection_commuting_squares}.
\end{proof}

\begin{prop}\label{prop:central-coefficients-general}
Consider the inclusion $\mn{\vec{d}} \subseteq \mn{\vec{n}}$, where $\vec{d}\in \N^k$ and $\vec{n}\in \N^l$, with inclusion matrix $\Lambda \in \mn{l\times k}(\N \cup \{0\})$. Let $\vec{t}\in \{(t_1,t_2,\cdots,t_l) \mid t_i>0\,\, 1\leq i\leq l \,\, \text{and}\,\, \vec{n}\cdot \vec{t}=1\}$, and let $E_{\vec{t}}: \mn{\vec{n}} \to \mn{\vec{d}}$ be the conditional expectation that preserves the tracial state on $\mn{\vec{n}}$ induced by $\vec{t}$.

Let $\{f_1,\dots,f_l\}$ and $\{e_1,\dots,e_k\}$ denote the minimal central projections of $\mn{\vec{n}}$ and $\mn{\vec{d}}$, respectively. Then, for every $x = \sum_{i=1}^l \beta_i f_i \in Z(\mn{\vec{n}})$, we have
\[
\begin{aligned}
E_{\vec{t}}(x) &= \sum_{j=1}^k \alpha_j e_j, \qquad \text{where} \qquad
\alpha_j = \frac{1}{s_j}\sum_{i=1}^l \beta_i \Lambda_{ij}t_i.
\end{aligned}
\]
Here, $\vec{s}= (s_1, s_2,\cdots s_k)= \Lambda^{T}\vec{t}$.
\end{prop}
\begin{proof}
Suppose $\sA:= \mn{\vec{n}}$ and $\sB:= \mn{\vec{d}}$. Let $\tau$ denote the tracial state on $\sA$ induced by $\vec{t}$, and let $\tau|_{\sB}$ be its restriction to $\sB$. Let $x = \sum_{i=1}^l \beta_i f_i \in Z(\sA)$.

Since $E_{\vec{t}}: \sA \to \sB$ is a conditional expectation, it is a $\sB$-$\sB$ bimodule map. Thus, for every $b \in \sB$, we have
\[
E_{\vec{t}}(x)b = E_{\vec{t}}(xb) = E_{\vec{t}}(bx) = bE_{\vec{t}}(x).
\]
Hence, $E_{\vec{t}}(x) \in Z(\sB)$, and consequently, we may write $E_{\vec{t}}(x) = \sum_{j=1}^k \alpha_j e_j$.

For each $i$ and $j$, the element $f_ie_j$ is the projection in $\mn{n_i}$, so
\[
\mathrm{Tr}_{n_i}(f_ie_j)=\Lambda_{ij}d_j,
\qquad\text{hence}\qquad
\tau(f_ie_j)=t_i\Lambda_{ij}d_j. \tag{1}
\]
Since $e_j=\sum_{i=1}^l f_ie_j$ (because $\sum_i f_i=1$), we get
\[
\tau(e_j)=d_j\sum_{i=1}^l\Lambda_{ij}t_i=d_j\,s_j, \tag{2}
\]
where $s_j=(\Lambda^T\vec{t})_j=\sum_{i}\Lambda_{ij}t_i$. 

Fix $j \in \{1,\dots,k\}$. By the trace-preserving property of $E_{\vec{t}}$ and the orthogonality of the minimal central projections $\{e_1,\dots,e_k\}$, we obtain
\[
\begin{aligned}
\alpha_j \tau(e_j)
&= \tau(E_{\vec{t}}(x)e_j)
 = \tau(xe_j) \\
&= \sum_{i=1}^l \beta_i \tau(f_i e_j).
\end{aligned}
\]
Then by $(1)$ and $(2)$, we obtain
\[
\alpha_j d_j s_j = \sum_{i=1}^l \beta_i \Lambda_{ij}d_j t_i.
\]
Dividing both sides by $d_j s_j$, we get
\[
\alpha_j = \frac{1}{s_j}\sum_{i=1}^l \beta_i \Lambda_{ij}t_i.
\]
This completes the proof.
\end{proof}

    \section{Factoriality of the Intersection of $4\times 4$ Spin Models}
    To construct a pair of index-$4$ spin model subfactors of the hyperfinite $\mathrm{II}_1$ factor $\kR$, we consider complex Hadamard matrices of order $4$ with parameters $a,b\in[0,\pi)$ of the form
\begin{equation}\label{eq:hadamard-4}
    \gfour[a] = \frac{1}{2}
    \begin{pmatrix}
         1 &  1 &  1 &  1 \\
        1 &  i e^{ia} & -1 & -i e^{ia} \\
        1 & -1 &  1 & -1 \\
        1 & -i e^{ia} & -1 &  i e^{ia}
    \end{pmatrix},
    \qquad
    \gfour[b] = \frac{1}{2}
    \begin{pmatrix}
         1 &  1 &  1 &  1 \\
        1 &  i e^{ib} & -1 & -i e^{ib} \\
        1 & -1 &  1 & -1 \\
        1 & -i e^{ib} & -1 &  i e^{ib}
    \end{pmatrix}.
\end{equation}
For any $a \in [0, 2\pi]$, let $\Deltan[4]  \subset \mn{4} $ denote the algebra of $4 \times 4$ diagonal matrices, let $\mI_4^{(k)} := \mI_4^{\otimes k}$ be the identity element of $\mn{4} ^{(k)} := \mn{4} ^{\otimes k}$, and consider the unitary matrices
\begin{equation}\label{eq:aux-unitaries}
\begin{aligned}
    \xi_a &= \frac{1}{2}
    \begin{pmatrix}
        1 & 1 & 1 & 1 \\
        -i & e^{ia} & i & -e^{ia} \\
        1 & -1 & 1 & -1 \\
        i & e^{ia} & -i & -e^{ia}
    \end{pmatrix},
    &
    W_1^{(a)} &= \mathrm{diag}(i,\, e^{-ia},\, -i,\, -e^{-ia}), \\[4pt]
    W_2^{(a)} &= \mathrm{diag}(1,\, -1,\, 1,\, -1),
    &
    W_3^{(a)} &= \mathrm{diag}(-i,\, e^{-ia},\, i,\, -e^{-ia}).
\end{aligned}
\end{equation}
As established by Bakshi and Guin~\cite[Theorem~3.1]{BG-2025}, the tower of the basic construction associated with a Hadamard unitary $\gfour[a]$ admits the explicit inductive description recalled below. Applying this construction simultaneously to a pair of Hadamard unitaries $\gfour[a]$ and $\gfour[b]$ yields a pair of spin model subfactors $\kR_{\gfour[a]} \subset \kR$ and $\kR_{\gfour[b]} \subset \kR$ of index $4$, as illustrated in Figure~\ref{fig:spin-model-tower}.

\begin{theorem}[{\cite[Theorem~3.1]{BG-2025}}]\label{thm:BG-tower}
    Let $a \in [0, \pi)$ be given. The tower of the basic construction for the inclusion $\mathbb{C} \subset (\gfour)\Deltan[4]  (\gfour)^*$ is given by
    \[
        \mathbb{C} \subset u_0 \Deltan[4]  u_0^* \subset u_1 \mn{4}  u_1^* \subset u_2 ( \mn{4}\otimes \Deltan[4] ) u_2^* \subset u_3 (\mn{4}  \otimes \mn{4} ) u_3^* \subset \cdots
    \]
    (with the convention $u_0 = \gfour$), where the unitary matrices $u_n$ are defined inductively as follows:
    \begin{enumerate}
        \item[\textnormal{(i)}] for $n \in \mathbb{N}$,
        \[
            u_{2n-1} = u_{2n-2}\otimes E_{11} + \sum_{j=1}^{3}  u_{2n-2}\bigl(\mI_4^{(n-1)} \otimes W_j^{(a)} \bigr) \otimes E_{j+1,j+1};
        \]
        \item[\textnormal{(ii)}] for $n \in \mathbb{N}$,
        \[
            u_{2n} = u_{2n-1}\bigl(\mI_4^{(n)} \otimes\xi_a \bigr).
        \]
    \end{enumerate}
\end{theorem}

\begin{figure}[htbp]
    \centering
    $$
\begin{array}{ccccc}
\kR_{\gfour[a]} & \lhook\joinrel\longrightarrow & \kR & \longleftarrow\joinrel\rhook & \kR_{\gfour[b]} \\
\vdots & & \vdots & & \vdots \\
\rotatebox{90}{$\lhook\joinrel\longrightarrow$} & & \rotatebox{90}{$\lhook\joinrel\longrightarrow$} & & \rotatebox{90}{$\lhook\joinrel\longrightarrow$} \\
u_{2n}(\mn{4}^{\otimes n}\otimes\Deltan[4])(u_{2n})^* & \lhook\joinrel\longrightarrow & \mn{4}^{\otimes (n+1)} & \longleftarrow\joinrel\rhook & v_{2n}(\mn{4}^{\otimes n}\otimes\Deltan[4])(v_{2n})^* \\
\rotatebox{90}{$\lhook\joinrel\longrightarrow$} & & \rotatebox{90}{$\lhook\joinrel\longrightarrow$} & & \rotatebox{90}{$\lhook\joinrel\longrightarrow$} \\
u_{2n-1}\mn{4}^{\otimes n}(u_{2n-1})^* & \lhook\joinrel\longrightarrow & \mn{4}^{\otimes n} \otimes \Deltan[4] & \longleftarrow\joinrel\rhook & v_{2n-1}\mn{4}^{\otimes n}(v_{2n-1})^* \\
\rotatebox{90}{$\lhook\joinrel\longrightarrow$} & & \rotatebox{90}{$\lhook\joinrel\longrightarrow$} & & \rotatebox{90}{$\lhook\joinrel\longrightarrow$} \\
\vdots & & \vdots & & \vdots \\
\rotatebox{90}{$\lhook\joinrel\longrightarrow$} & & \rotatebox{90}{$\lhook\joinrel\longrightarrow$} & & \rotatebox{90}{$\lhook\joinrel\longrightarrow$} \\
u_2(\mn{4}\otimes\Deltan[4])u_2^* & \lhook\joinrel\longrightarrow & \mn{4}^{\otimes 2} & \longleftarrow\joinrel\rhook & v_2(\mn{4}\otimes\Deltan[4])v_2^* \\
\rotatebox{90}{$\lhook\joinrel\longrightarrow$} & & \rotatebox{90}{$\lhook\joinrel\longrightarrow$} & & \rotatebox{90}{$\lhook\joinrel\longrightarrow$} \\
u_1\mn{4}u_1^* & \lhook\joinrel\longrightarrow & \mn{4}\otimes\Deltan[4] & \longleftarrow\joinrel\rhook & v_1\mn{4}v_1^* \\
\rotatebox{90}{$\lhook\joinrel\longrightarrow$} & & \rotatebox{90}{$\lhook\joinrel\longrightarrow$} & & \rotatebox{90}{$\lhook\joinrel\longrightarrow$} \\
u\Deltan[4] u^* & \lhook\joinrel\longrightarrow & \mn{4} & \longleftarrow\joinrel\rhook & v\Deltan[4] v^* \\
\rotatebox{90}{$\lhook\joinrel\longrightarrow$} & & \rotatebox{90}{$\lhook\joinrel\longrightarrow$} & & \rotatebox{90}{$\lhook\joinrel\longrightarrow$} \\
\C & \lhook\joinrel\longrightarrow & \Deltan[4] & \longleftarrow\joinrel\rhook & \C
\end{array}
$$

    \caption{A pair of spin model subfactors $\kR_{\gfour[a]} \subset \kR$ and $\kR_{\gfour[b]} \subset \kR$, each of index $4$.}
    \label{fig:spin-model-tower}
\end{figure}

\begin{notation}
    We introduce some notation that will be used throughout this article. For $n\in \N $, let
\begin{align*}
    \sA_{n}&:= \mn{4}^{\otimes n} \otimes \Deltan[4],\\
    \sB^u_{n}&:= u_{2n-1}(\mn{4}^{\otimes n} \otimes \C) u^*_{2n-1},\quad u:=\gfour[a]\\
    \sB^v_{n}&:= v_{2n-1}(\mn{4}^{\otimes n} \otimes \C) v^*_{2n-1}, \quad v:=\gfour[b]\\
    \sC_{n}&:= \sB^u_{n} \cap \sB^v_{n}.
\end{align*}
These algebras correspond to the odd steps in the towers of basic constructions (see Figure \ref{fig:spin-model-tower}). Moreover, we have
\begin{align*}
   \kR &=  \overline{\bigcup_{n\geq 1} \sA_{n}}^{w.o.t.} \qquad \kR_{\gfour[a]}= \overline{\bigcup_{n\geq 1} \sB^u_{n}}^{w.o.t.}\\
   \kR_{\gfour[b]} &= \overline{\bigcup_{n\geq 1} \sB^v_{n}}^{w.o.t.} \qquad \kR_{\gfour[a]}\cap \kR_{\gfour[b]}= \overline{\bigcup_{n\geq 1} \sC_{n}}^{w.o.t.}
\end{align*}
For each $n\in \N$, we also define
\begin{align*}
    T_n &:= (u_{2n-2}^*v_{2n-2})^2,\\
    \sD_n &:= \{T_n\}' \cap \mn{4}^{\otimes n}.
\end{align*}

\begin{figure}[htbp]
    \centering
    $$
    \begin{array}{ccc}
    \kR_{\gfour[a]}\cap\kR_{\gfour[b]} &  \lhook\joinrel\longrightarrow  & \kR \\
    \vdots & & \vdots \\
    \rotatebox{90}{$\lhook\joinrel\longrightarrow$} & &
    \rotatebox{90}{$\lhook\joinrel\longrightarrow$} \\
    \sC_n & \lhook\joinrel\longrightarrow &
    \mn{4}^{\otimes n}\otimes\Deltan[4] \\
    \rotatebox{90}{$\lhook\joinrel\longrightarrow$} & &
    \rotatebox{90}{$\lhook\joinrel\longrightarrow$} \\
    \vdots & & \vdots \\
    \rotatebox{90}{$\lhook\joinrel\longrightarrow$} & &
    \rotatebox{90}{$\lhook\joinrel\longrightarrow$} \\
    \sC_2 & \lhook\joinrel\longrightarrow &
    \mn{4}^{\otimes 2}\otimes\Deltan[4] \\
    \rotatebox{90}{$\lhook\joinrel\longrightarrow$} & &
    \rotatebox{90}{$\lhook\joinrel\longrightarrow$} \\
    \sC_1 & \lhook\joinrel\longrightarrow &
    \mn{4}\otimes\Deltan[4]
    \end{array}
    $$
    \caption{The intersection subfactor
    $\kR_{\gfour[a]}\cap\kR_{\gfour[b]}\subset\kR$.}
    \label{fig:intersection-tower}
\end{figure}
\end{notation}

\begin{theorem}{\cite[Theorem 4.5]{BG-2025}}\label{thm:bakshi-guin}
    Let $a, b \in [0, \pi)$ be such that $\frac{a-b}{\pi} \in \Q$. Then $\kR_{\gfour[a]} \cap \kR_{\gfour[b]}$ is a factor.
\end{theorem}

We now prove this result under the assumption that $a,b \in [0,\pi)$ and $\frac{a-b}{\pi}\notin \Q$. To this end, we first establish some preliminary lemmas.

\begin{lem}{\cite[Proposition 3.11]{BG-2025}}\label{lem:identification of C_n}
Let $n \ge 1$ be an integer. Then the map
\[
\Phi_n:\sD_n\longrightarrow\sC_n,\qquad
\Phi_n(x)=u_{2n-1}(x\otimes 1_4)u_{2n-1}^*
\]
defines a spatial isomorphism. In particular, we have
\[
\sC_n=\operatorname{Ad}_{u_{2n-1}}(\sD_n\otimes 1_4).
\]
\end{lem}
\begin{proof}
By factoring out the common unitary conjugation, we can write
\[
\sC_n = \operatorname{Ad}_{u_{2n-1}}\big(
(\mn{4}^{\otimes n} \otimes \mathbb{C}1_4)
\cap
\operatorname{Ad}_{u_{2n-1}^*v_{2n-1}}(\mn{4}^{\otimes n} \otimes \mathbb{C}1_4)
\big).
\]
We claim that the inner intersection is precisely $\sD_n\otimes 1_4$.

Indeed, an element $\zeta$ belongs to this intersection if and only if there exist $A,B\in\mn{4}^{\otimes n}$ such that
\[
\zeta=A\otimes 1_4
=\operatorname{Ad}_{u_{2n-1}^*v_{2n-1}}(B\otimes 1_4).
\]
By \cite[Lemma 3.8]{BG-2025}, we have
\[
u_{2n-1}^*v_{2n-1}
=\operatorname{bl-diag}\{V,V^*,V,V^*\},
\qquad
V=u_{2n-2}^*v_{2n-2}.
\]
Comparing the diagonal blocks gives
\[
A=\operatorname{Ad}_V(B)
=\operatorname{Ad}_{V^*}(B).
\]
It follows that
\[
A=\operatorname{Ad}_{V^2}(A)
=\operatorname{Ad}_{T_n}(A),
\]
and hence $A\in\sD_n$.

Conversely, for any $A\in\sD_n$, choosing $B=\operatorname{Ad}_{V^*}(A)$ satisfies the above block equations, since $A$ commutes with $T_n=V^2$. Therefore,
\[
(\mn{4}^{\otimes n}\otimes\mathbb{C}1_4)
\cap
\operatorname{Ad}_{u_{2n-1}^*v_{2n-1}}(\mn{4}^{\otimes n}\otimes\mathbb{C}1_4)
=\sD_n\otimes 1_4.
\]
Consequently,
\[
\sC_n=\operatorname{Ad}_{u_{2n-1}}(\sD_n\otimes 1_4).
\]
Thus, the map
\[
\Phi_n:\sD_n\longrightarrow\sC_n,\qquad
\Phi_n(x)=u_{2n-1}(x\otimes 1_4)u_{2n-1}^*
\]
is a spatial isomorphism, completing the proof.
\end{proof}

The following result is well known in the literature and can be viewed as a consequence of the spectral theorem. We include a proof for the sake of completeness.

\begin{lem}\label{lem:artin-type-decomposition}
Let $X \in \mn{N}$ be a normal matrix with distinct eigenvalues $\lambda_1, \dots, \lambda_r$ of geometric multiplicities $m(\lambda_1), \dots, m(\lambda_r)$. Then 
\[
\{X\}' \cap \mn{N} \cong \bigoplus_{j=1}^r \mn{m(\lambda_j)},
\]
with $\sum_{j=1}^r m(\lambda_j) = N$.
\end{lem}

\begin{proof}
By the spectral theorem, the normal matrix $X$ can be unitarily diagonalised as 
$$
X = U \operatorname{diag}\{\lambda_1 1_{m(\lambda_1)}, \dots, \lambda_r 1_{m(\lambda_r)}\} U^*.$$
Then by \cite[Lemma 3.12]{BG-2025} any matrix commuting with $X$ is itself block-diagonal with the exact same block sizes. Thus, the relative commutant is isomorphic to the direct sum of the full matrix algebras acting on each corresponding eigenspace, yielding 
$$\{X\}' \cap \mn{N} \cong \bigoplus_{j=1}^r \mn{m(\lambda_j)}.
$$ Finally, the sum of the geometric multiplicities of all eigenspaces strictly equals the total dimension $N$, giving $\sum_{j=1}^r m(\lambda_j) = N$.
\end{proof}

The preceding lemma suggests that, in order to understand the finite-dimensional $C^*$-algebra $\sD_n$, it suffices to determine the eigenvalues of the unitary matrix $T_n$, together with their multiplicities. The following theorem, proved in \cite{BG-2025}, provides a complete description of the spectrum of $T_n$. We state it here without proof.

\begin{theorem}{\cite[Proposition 3.16]{BG-2025}}\label{thm:spectrum-T-n}
Let $a, b \in [0, \pi)$ be such that $\frac{a-b}{\pi} \notin \mathbb{Q}$. Suppose $\Theta := e^{i(b-a)}$. Then for the matrix $T_n$, we have
\[
\sigma(T_n) =
\begin{cases}
\left\{ \Theta^{2j} : j \in
\left\{0,\pm 1,\pm 2,\ldots,\pm\frac{n-1}{2},
\frac{n+1}{2}\right\} \right\},
& \text{if } n \text{ is odd},\\[6pt]
\left\{ \Theta^{2j} : j \in
\left\{0,\pm 1,\pm 2,\ldots,\pm\frac{n}{2}\right\} \right\},
& \text{if } n \text{ is even}.
\end{cases}
\]
\end{theorem}

\begin{notation}
    For every $n\geq 1$, define the map $\psi_n: \sigma(T_n) \to \Z$ by $\psi_n(\Theta^{2r}):= r$. Let $L_n := \psi_n(\sigma(T_n))$.
\end{notation}

Combining the preceding two results, we obtain an explicit decomposition of the finite-dimensional $C^*$-algebra $\sD_n$ in terms of the eigenspaces of $T_n$. In particular, the dimensions of these eigenspaces determine the matrix blocks appearing in the decomposition, while the corresponding spectral projections give the minimal central projections of $\sD_n$. We record this observation in the following lemma.

\begin{lem}\label{lem:decomposition-D_n}
For each $r \in L_n$, let $E^{(n)}_r := \ker(T_n - \Theta^{2r}1)$ be the eigenspace of $T_n$ corresponding to the eigenvalue $\Theta^{2r}$. Denote by $d_n(r) := \dim E^{(n)}_r$ its dimension and by $e^{n}_{r}$ the orthogonal projection onto $E^{(n)}_r$. Then the relative commutant $\sD_n$ admits the decomposition
\[
\sD_n = \bigoplus_{r \in L_n} \sB(E^{(n)}_r) \cong \bigoplus_{r \in L_n} \mn{d_n(r)},
\]
where $\sum_{r\in L_n}d_n(r)=4^n$. Moreover, the projections $e^{n}_{r}$, for $r \in L_n$, are precisely the minimal central projections of $\sD_n$.
\end{lem}
\begin{proof}
By Theorem \ref{thm:spectrum-T-n}, spectrum of $T_n$ consists entirely of the values $\Theta^{2r}$ for $r \in L_n$. Because $\frac{a-b}{\pi} \notin \mathbb{Q}$, the parameter $\Theta$ is not a root of unity. This ensures that the map $\psi_n(\Theta^{2r}) = r$ is strictly injective, meaning the eigenvalues $\Theta^{2r}$ are pairwise distinct for all $r \in L_n$.

Since $T_n \in \mn{4}^{\otimes n}$ is a normal matrix with distinct eigenvalues $\Theta^{2r}$ of geometric multiplicity $d_n(r)$, we can apply Lemma \ref{lem:artin-type-decomposition} directly to $X = T_n$. Therefore $\sD_n$ decomposes exactly as the orthogonal direct sum of the full matrix algebras acting on its respective eigenspaces. This establishes the structural identification
\[
\sD_n = \bigoplus_{r \in L_n} \sB(E^{(n)}_r) \cong \bigoplus_{r \in L_n} \mn{d_n(r)}.
\]
Also, since $d_n(r)$ is the geometric multiplicity corresponding to the eigen value $\Theta^{2r}$ for every $r\in L_n$. Thus, we have  $$\sum_{r\in L_n}d_n(r)= 4^n.
$$

Finally, the center of a direct sum of full matrix algebras is spanned entirely by the identity operators of the individual block summands. In this spatial decomposition, the identity operator acting on the block $B(E^{(n)}_r)$ is precisely the orthogonal projection $e^{n}_{r}$ onto the eigenspace $E^{(n)}_r$. Consequently, the minimal central projections of the algebra $D_n$ are exactly the projections $e^{n}_{r}$ for $r \in L_n$.
\end{proof}

The following lemma describes the recursive decomposition of $T_{n+1}$ in terms of $T_n$, which will be useful in understanding the structure of $\sD_n$ for every $n\in\N$.

\begin{lem}\label{lem:T_n_decomposition}
For each $n \ge 1$, there exists a unitary $U \in \mn{4}^{\otimes (n+1)}$ such that
\[
U T_{n+1} U^* = T_n \oplus T_n \oplus T_n^* \oplus \Theta^2 T_n^*.
\]
\end{lem}
\begin{proof}
Consider the following matrices, as in \cite{BG-2025}:
\begin{equation*}
p = \frac{1}{2}\begin{pmatrix}
1 & 0 & 1 & 0 \\
0 & 1 & 0 & 1 \\
1 & 0 & 1 & 0 \\
0 & 1 & 0 & 1
\end{pmatrix}, \qquad
q(\Theta) = \frac{1}{2} \begin{pmatrix}
1 & 0 & -1 & 0 \\
0 & \Theta & 0 & -\Theta \\
-1 & 0 & 1 & 0 \\
0 & -\Theta & 0 & \Theta
\end{pmatrix}.
\end{equation*}

By \cite[Lemma 3.7]{BG-2025}, we have
\[
u_{2n}^* v_{2n}
= u_{2n-2}^* v_{2n-2} \otimes p
+ v_{2n-2}^* u_{2n-2} \otimes q(\Theta).
\]
Since $p$ is a projection, $pq(\Theta) = q(\Theta)p = 0$, and $q(\Theta)^2 = q(\Theta^2)$ by \cite[Lemma 3.13 (iii)]{BG-2025}, squaring the above identity gives
\[
(u_{2n}^* v_{2n})^2
= (u_{2n-2}^* v_{2n-2})^2 \otimes p
+ (v_{2n-2}^* u_{2n-2})^2 \otimes q(\Theta^2).
\]
Since
\[
(v_{2n-2}^* u_{2n-2})^2
= \big((u_{2n-2}^* v_{2n-2})^2\big)^*
= T_n^*,
\]
we obtain
\[
T_{n+1} = T_n \otimes p + T_n^* \otimes q(\Theta^2).
\]

Now, consider the self-adjoint unitary matrix
\[
W = \frac{1}{\sqrt{2}} \begin{bmatrix}
1 & 0 & 1 & 0 \\
0 & 1 & 0 & 1 \\
1 & 0 & -1 & 0 \\
0 & 1 & 0 & -1
\end{bmatrix}.
\]
A direct computation shows that
\[
WpW = \operatorname{diag}\{1,1,0,0\}
\quad \text{and} \quad
Wq(\Theta^2)W = \operatorname{diag}\{0,0,1,\Theta^2\}.
\]

Let $U = 1_{\mn{4}^{\otimes n}} \otimes W$. Then
\[
UT_{n+1}U^*
= T_n \otimes (WpW) + T_n^* \otimes (Wq(\Theta^2)W).
\]
Substituting the above diagonal forms, we obtain
\[
UT_{n+1}U^*
= T_n \otimes \operatorname{diag}\{1,1,0,0\}
+ T_n^* \otimes \operatorname{diag}\{0,0,1,\Theta^2\}.
\]
Evaluating this block-diagonal expression gives
\[
UT_{n+1}U^*
= T_n \oplus T_n \oplus T_n^* \oplus \Theta^2 T_n^*,
\]
which completes the proof.
\end{proof}

The following Lemma is a slight modification of the \cite[Lemma 3.14]{BG-2025}.

\begin{lem}\label{lem:embedding_inclusion}
For each integer $n \geq 1$, define the natural embedding $\iota_n: \mn{4}^{\otimes n} \to \mn{4}^{\otimes (n+1)}$ by $\iota_n(x) = x \otimes 1_{\mn{4}}$. Then $\iota_n(\sD_n) \subseteq \sD_{n+1}$, and we have the identity $L_{n+1} = L_n \cup (-L_n) \cup (1-L_n)$.
\end{lem}
\begin{proof}
First, observe that, by definition, $xT_n = T_nx$ for every $x \in \sD_n$. Since $T_n$ is unitary, we also have $xT_n^* = T_n^*x$. Recall from the proof of Lemma \ref{lem:T_n_decomposition} that
\[
T_{n+1} = T_n \otimes p + T_n^* \otimes q(\Theta^2).
\]
Thus, for any $x \in \sD_n$, we obtain
\begin{align*}
 (x \otimes 1_{\mn{4}}) T_{n+1} 
 &= (x \otimes 1_{\mn{4}})(T_n \otimes p + T_n^* \otimes q(\Theta^2)) \\
 &= xT_n \otimes p + xT_n^* \otimes q(\Theta^2) \\
 &= T_nx \otimes p + T_n^*x \otimes q(\Theta^2) \\
 &= (T_n \otimes p + T_n^* \otimes q(\Theta^2))(x \otimes 1_{\mn{4}}) \\
 &= T_{n+1}(x \otimes 1_{\mn{4}}).
\end{align*}
It follows that $x \otimes 1_{\mn{4}} \in \sD_{n+1}$, and hence $\iota_n(\sD_n) \subseteq \sD_{n+1}$.

Next, by Lemma \ref{lem:T_n_decomposition}, there exists a unitary $U = 1_{\mn{4}^{\otimes n}} \otimes W$ such that
\[
\widetilde{T} := UT_{n+1}U^* = T_n \oplus T_n \oplus T_n^* \oplus \Theta^2 T_n^*.
\]
Consequently, $\Theta^{2s} \in \sigma(T_{n+1}) = \sigma(\widetilde{T})$ if and only if $\Theta^{2s}$ belongs to the spectrum of at least one of the four direct summands of $\widetilde{T}$. Considering each summand separately, we obtain the following equivalences:
\begin{enumerate}
    \item[(i)] $\Theta^{2s} \in \sigma(T_n) \iff s \in L_n$.

    \item[(ii)] $\Theta^{2s} \in \sigma(T_n^*) \iff \Theta^{-2s} \in \sigma(T_n) \iff -s \in L_n$.

    \item[(iii)] $\Theta^{2s} \in \sigma(\Theta^2 T_n^*) \iff \Theta^{2(s-1)} \in \sigma(T_n^*) \iff \Theta^{2(1-s)} \in \sigma(T_n) \iff 1-s \in L_n$.
\end{enumerate}
Combining these equivalences, we conclude that
\[
L_{n+1} = L_n \cup (-L_n) \cup (1-L_n).
\]
\end{proof}

\begin{lem}\label{lem:multiplicities}
For $r \in L_n$ and $s \in L_{n+1}$, the multiplicity $a_{s,r}$ of the summand $\mathcal{B}(E^{(n)}_r)$ in $\mathcal{B}(E^{(n+1)}_s)$ under the embedding $\iota_n$ is given by
\[
a_{s,r} = 2\delta_{s,r} + \delta_{s,-r} + \delta_{s,1-r}.
\]
Consequently, the dimensions of the eigenspaces satisfy
\[
d_{n+1}(s) = 2d_n(s) + d_n(-s) + d_n(1-s)
\]
for all $s \in \mathbb{Z}$.
\end{lem}
\begin{proof}
By Lemma \ref{lem:T_n_decomposition}, there exists a unitary $U = 1_{\mn{4}^{\otimes n}} \otimes W$ such that
\[
\widetilde{T} := UT_{n+1}U^* = T_n \oplus T_n \oplus T_n^* \oplus \Theta^2 T_n^*.
\]
Let $\widetilde{E}_s := \ker(\widetilde{T} - \Theta^{2s}1) = UE^{(n+1)}_s$.

A block vector $v = (v_1,v_2,v_3,v_4)$ belongs to $\widetilde{E}_s$ if and only if $\widetilde{T}v = \Theta^{2s}v$. Considering the four block components separately, we obtain:
\begin{enumerate}
    \item[(i)] $T_n v_1 = \Theta^{2s}v_1$, so $v_1 \in E^{(n)}_s$.
    \item[(ii)] $T_n v_2 = \Theta^{2s}v_2$, so $v_2 \in E^{(n)}_s$.
    \item[(iii)] $T_n^*v_3 = \Theta^{2s}v_3$. Since $T_n$ is unitary, this is equivalent to $T_nv_3 = \Theta^{-2s}v_3$, so $v_3 \in E^{(n)}_{-s}$.
    \item[(iv)] $\Theta^2T_n^*v_4 = \Theta^{2s}v_4$. Equivalently, $T_nv_4 = \Theta^{2(1-s)}v_4$, so $v_4 \in E^{(n)}_{1-s}$.
\end{enumerate}
Consequently, we obtain the decomposition
\[
\widetilde{E}_s = E^{(n)}_s \oplus E^{(n)}_s \oplus E^{(n)}_{-s} \oplus E^{(n)}_{1-s}.
\]
and 
\[
E_s^{(n+1)} \cong E^{(n)}_s \oplus E^{(n)}_s \oplus E^{(n)}_{-s} \oplus E^{(n)}_{1-s}.
\]
Taking dimensions gives
\[
d_{n+1}(s) = 2d_n(s) + d_n(-s) + d_n(1-s).
\]

We now compute the multiplicity of the inclusion. Let $x \in \mathcal{B}(E^{(n)}_r) \subseteq \sD_n$. By Lemmas \ref{lem:T_n_decomposition} and \ref{lem:embedding_inclusion}, the conjugate of $\iota_n(x)$ under $U$ is given by
\[
U\iota_n(x)U^* = x \oplus x \oplus x \oplus x.
\]
Moreover, by Lemma \ref{lem:decomposition-D_n}, $x$ acts non-trivially only on $E^{(n)}_r$ and vanishes on $E^{(n)}_k$ for every $k \neq r$.

Restricting $U\iota_n(x)U^*$ to the target eigenspace
\[
\widetilde{E}_s = E^{(n)}_s \oplus E^{(n)}_s \oplus E^{(n)}_{-s} \oplus E^{(n)}_{1-s},
\]
we see that $x$ acts non-trivially precisely on those components that coincide with $E^{(n)}_r$. The four components contribute as follows:
\begin{itemize}
    \item The first component contributes $\delta_{s,r}$.
    \item The second component contributes $\delta_{s,r}$.
    \item The third component contributes $\delta_{s,-r}$.
    \item The fourth component contributes $\delta_{s,1-r}$.
\end{itemize}
Therefore, the multiplicity of $\mathcal{B}(E^{(n)}_r)$ in $\mathcal{B}(E^{(n+1)}_s)$ is
\[
a_{s,r} = 2\delta_{s,r} + \delta_{s,-r} + \delta_{s,1-r},
\]
as required.
\end{proof}

To describe the inclusions $\sD_n \subseteq \sD_{n+1}$ uniformly as $n$ varies, we shall identify their inclusion matrices with finite submatrices of a single infinite matrix. For this purpose, we first fix an enumeration of $\mathbb{Z}$ and introduce an infinite symmetric tridiagonal matrix that records the multiplicities arising in these inclusions.

\begin{lem}\label{lem:tridiagonal_inclusion}
Order the integers in $\mathbb{Z}$ by setting $\lambda_0 = 0$, $\lambda_{2m-1} = m$, and $\lambda_{2m} = -m$ for all $m \ge 1$. Let $A$ be the infinite symmetric tridiagonal matrix whose diagonal entries are given by $A_{0,0} = 3$ and $A_{k,k} = 2$ for $k \ge 1$, and whose off-diagonal entries satisfy $A_{k,k+1} = A_{k+1,k} = 1$ for all $k \ge 0$.

Then, for every $n \ge 1$, we have
\[
L_n = \{\lambda_0, \ldots, \lambda_n\}.
\]
Furthermore, for $0 \le j \le n$ and $0 \le k \le n+1$, the multiplicity $a_{\lambda_k,\lambda_j}$ is given by
\[
a_{\lambda_k,\lambda_j}=A_{k,j}.
\]
In particular, the inclusion matrix associated with $\sD_n \subseteq \sD_{n+1}$ is precisely the $(n+2)\times(n+1)$ upper-left submatrix of $A$.
\end{lem}
\begin{proof}
By Lemma \ref{lem:embedding_inclusion}, the eigenvalue index sets satisfy the recurrence
\[
L_{n+1} = L_n \cup (-L_n) \cup (1-L_n).
\]
For each $r \in \mathbb{Z}$, define $\mathrm{T}(r) = \{r,-r,1-r\}$. By Lemma \ref{lem:multiplicities}, the multiplicities are given by
\[
a_{s,r} = 2\delta_{s,r} + \delta_{s,-r} + \delta_{s,1-r}.
\]
Thus, the possible indices $s$ for which $a_{s,r}$ is non-zero are precisely the elements of $\mathrm{T}(r)$. We now express these indices in terms of the enumeration $(\lambda_k)_{k\geq 0}$.

We consider the following three cases.

\begin{enumerate}
    \item[(i)] For $k=0$, we have $r=\lambda_0=0$. Hence, $\mathrm{T}(0)=\{0,1\}$, and the corresponding multiplicities are $a_{0,0}=3$ and $a_{1,0}=1$. Since $\lambda_0=0$ and $\lambda_1=1$, the non-zero multiplicities occur precisely at $s=\lambda_0$ and $s=\lambda_1$.

    \item[(ii)] Let $k=2m-1$ for some $m\geq 1$. Then $r=\lambda_{2m-1}=m$, and $\mathrm{T}(m)=\{m,-m,1-m\}$. The corresponding multiplicities are $a_{m,m}=2$, $a_{-m,m}=1$, and $a_{1-m,m}=1$. By the definition of the enumeration, $-m=\lambda_{2m}=\lambda_{k+1}$ and $1-m=-(m-1)=\lambda_{2m-2}=\lambda_{k-1}$. These identities also hold when $m=1$, since $\lambda_0=0$. Therefore, the non-zero multiplicities occur precisely at $s=\lambda_{k-1},\lambda_k,\lambda_{k+1}$.

    \item[(iii)] Let $k=2m$ for some $m\geq 1$. Then $r=\lambda_{2m}=-m$, and $\mathrm{T}(-m)=\{-m,m,1+m\}$. The corresponding multiplicities are $a_{-m,-m}=2$, $a_{m,-m}=1$, and $a_{1+m,-m}=1$. Again, by the definition of the enumeration, $m=\lambda_{2m-1}=\lambda_{k-1}$ and $1+m=\lambda_{2m+1}=\lambda_{k+1}$. Hence, the non-zero multiplicities occur precisely at $s=\lambda_{k-1},\lambda_k,\lambda_{k+1}$.
\end{enumerate}

Combining the three cases, we obtain, for every $k,j\geq 0$,
\[
a_{\lambda_k,\lambda_j} =
\begin{cases}
3, & k=j=0,\\
1, & k=0,\ j=1,\\
2, & k=j\geq 1,\\
1, & k\geq 1,\ j=k-1 \text{ or } j=k+1,\\
0, & \text{otherwise}.
\end{cases}
\]
Comparing this expression with the definition of $A$, we conclude that $a_{\lambda_k,\lambda_j}=A_{k,j}$ for all $j,k\geq 0$.

We next establish the description of $L_n$. We proceed by induction on $n$. For $n=1$, direct computation of $T_1=(G_a^*G_b)^2$ gives $L_1=\{0,1\}$. Suppose that, for some $n\geq 1$, $L_n=\{\lambda_0,\ldots,\lambda_n\}$. Using the recurrence relation, we obtain
\[
L_{n+1}=\bigcup_{k=0}^{n}\mathrm{T}(\lambda_k).
\]
By the computations above, $\mathrm{T}(\lambda_0)=\{\lambda_0,\lambda_1\}$, while $\mathrm{T}(\lambda_k)=\{\lambda_{k-1},\lambda_k,\lambda_{k+1}\}$ for every $k\geq 1$. It follows that $L_{n+1}\subseteq\{\lambda_0,\ldots,\lambda_{n+1}\}$. Conversely, since $\lambda_0\in L_n$ and $\lambda_{k+1}\in\mathrm{T}(\lambda_k)$ for every $0\leq k\leq n$, we have $\{\lambda_0,\ldots,\lambda_{n+1}\}\subseteq L_{n+1}$. Therefore, $L_{n+1}=\{\lambda_0,\ldots,\lambda_{n+1}\}$. This completes the induction.

Finally, since $L_n=\{\lambda_0,\ldots,\lambda_n\}$ and $L_{n+1}=\{\lambda_0,\ldots,\lambda_{n+1}\}$, the inclusion matrix associated with $\sD_n\subseteq\sD_{n+1}$ has entries $a_{\lambda_k,\lambda_j}$, where $0\leq k\leq n+1$ and $0\leq j\leq n$. By the multiplicity formula established above, these entries are precisely $A_{k,j}$. Hence, the inclusion matrix is the $(n+2)\times(n+1)$ upper-left submatrix of $A$.
\end{proof}

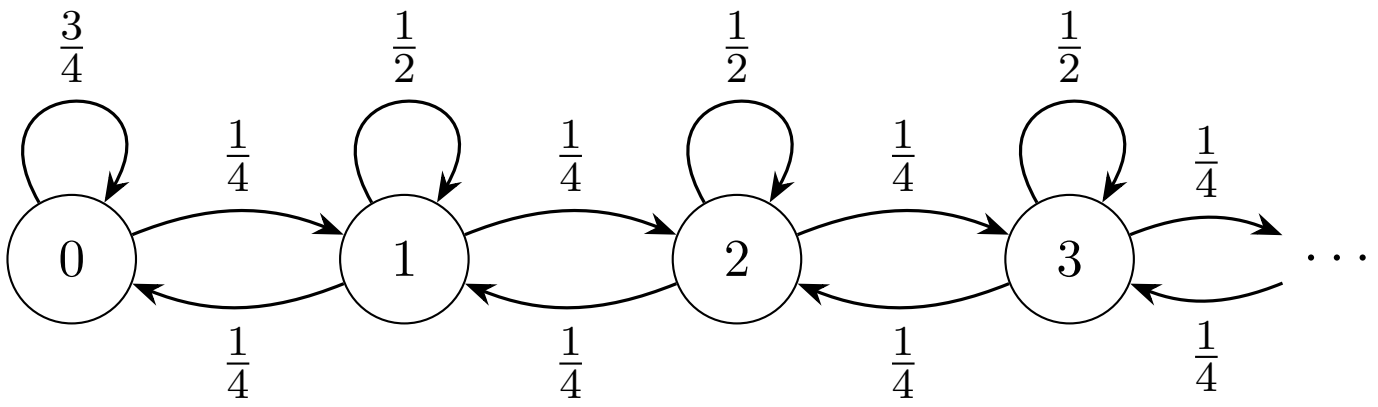
\begin{figure}[htbp]
\centering
\begin{tikzpicture}[
    >=Stealth,
    node distance=2.2cm,
    on grid,
    auto,
    state/.style={circle, draw, minimum size=0.85cm, font=\small},
    every edge/.style={draw, ->, semithick},
    every loop/.style={min distance=9mm, in=60, out=120, looseness=6}
]

    % States
    \node[state] (0) {$0$};
    \node[state] (1) [right=of 0] {$1$};
    \node[state] (2) [right=of 1] {$2$};
    \node[state] (3) [right=of 2] {$3$};
    \node        (dots) [right=1.8cm of 3] {$\cdots$};

    % Self-loops
    \path
        (0) edge [loop above] node {$\tfrac{3}{4}$} (0)
        (1) edge [loop above] node {$\tfrac{1}{2}$} (1)
        (2) edge [loop above] node {$\tfrac{1}{2}$} (2)
        (3) edge [loop above] node {$\tfrac{1}{2}$} (3);

    % Forward transitions
    \path[bend left=22]
        (0) edge node {$\tfrac{1}{4}$} (1)
        (1) edge node {$\tfrac{1}{4}$} (2)
        (2) edge node {$\tfrac{1}{4}$} (3)
        (3) edge node {$\tfrac{1}{4}$} (dots);

    % Backward transitions
    \path[bend left=22]
        (1) edge node {$\tfrac{1}{4}$} (0)
        (2) edge node {$\tfrac{1}{4}$} (1)
        (3) edge node {$\tfrac{1}{4}$} (2)
        (dots) edge node {$\tfrac{1}{4}$} (3);

\end{tikzpicture}
\caption{Transition diagram of the lazy simple symmetric random walk on $\mathbb{Z}_{\ge 0}$ with a reflecting boundary at $0$.}
\label{fig:lazy-rw}
\end{figure}

\begin{notation}
    \label{not:def_of_p}
    For $j \in L_n$ and $i \in L_{n+1}$, define $P(i,j) := a_{\lambda_i,\lambda_j}/4$, where $a_{\lambda_i,\lambda_j}$ is as in Lemma \ref{lem:tridiagonal_inclusion}. With respect to the integer ordering $\lambda_k$ established in Lemma~\ref{lem:tridiagonal_inclusion}, these entries collectively define the matrix $P = A/4$, where $A$ is the symmetric tridiagonal inclusion matrix described in the same lemma. Therefore we have
    \[
        P = \begin{pmatrix}
            \tfrac{3}{4} & \tfrac{1}{4} & 0 & 0 & \cdots \\[4pt]
            \tfrac{1}{4} & \tfrac{1}{2} & \tfrac{1}{4} & 0 & \cdots \\[4pt]
            0 & \tfrac{1}{4} & \tfrac{1}{2} & \tfrac{1}{4} & \cdots \\[4pt]
            0 & 0 & \tfrac{1}{4} & \tfrac{1}{2} & \ddots \\[4pt]
            \vdots & \vdots & \vdots & \ddots & \ddots
        \end{pmatrix}.
    \]
    In particular, $P$ is the transition probability matrix of the lazy simple symmetric random walk on $\mathbb{Z}_{\ge 0}$ with a reflecting boundary at $0$ (see Figure~\ref{fig:lazy-rw}): from any state $j \ge 1$, the walk stays put with probability $\tfrac{1}{2}$ and moves to $j \pm 1$ with probability $\tfrac{1}{4}$ each, while from $0$ it stays put with probability $\tfrac{3}{4}$ and moves to $1$ with probability $\tfrac{1}{4}$.
\end{notation}

\begin{lem}\label{lem:conditional_expectation_centers}
If $y=\sum_{i=0}^{n+1}\beta_i^{n+1}e_i^{n+1}\in Z(\sD_{n+1})$, then
\[
E_{\sD_n}^{\sD_{n+1}}(y)=\sum_{j=0}^n\alpha_j^n e_j^n,
\qquad \alpha_j^n=\sum_{i=0}^{n+1}P(j,i)\beta_i^{n+1}.
\]
\end{lem}
\begin{proof}
The traces of minimal projections in the two algebras are respectively $4^{-n}$ and $4^{-(n+1)}$. Proposition \ref{prop:central-coefficients-general} therefore gives the coefficient $4^n A_{i,j}4^{-(n+1)}=P(j,i)$.
\end{proof}

\begin{remark}
    The coefficients in Lemma \ref{lem:conditional_expectation_centers} have the interpretation
\[
P(j,i)=\frac{\tau(e_j^n e_i^{n+1})}{\tau(e_j^n)}.
\]
They are transition probabilities, since the projections at successive levels commute and $\sum_i e_i^{n+1}=1$. Under the above enumeration, $P$ describes a reflected lazy random walk on the nonnegative integers.
\end{remark}

\begin{theorem}\label{thm:stoca-mat-ineq}
Let $P$ be the transition probability matrix of the lazy simple symmetric random walk on $\mathbb{Z}_{\ge 0}$ with a reflecting boundary at $0$, as defined in Notation~\ref{not:def_of_p}. Then, for all initial states $s,t \in \mathbb{Z}_{\ge 0}$ and every $m \ge 1$, the $m$-step transition distributions $P^m(s,\cdot)$ and $P^m(t,\cdot)$ satisfy
\[
    \sum_{\ell \ge 0} \bigl|P^m(s,\ell) - P^m(t,\ell)\bigr| \;\le\; 2\,|s-t|\,4^{-m}\binom{2m}{m}.
\]
In particular, the total variation distance between $P^m(s,\cdot)$ and $P^m(t,\cdot)$ vanishes as $m \to \infty$; equivalently,
\[
    \lim_{m\to\infty}\sum_{\ell \ge 0} \bigl|P^m(s,\ell) - P^m(t,\ell)\bigr| = 0.
\]
\end{theorem}
 \begin{proof}
Let $(\xi_k)_{k\geq 1}$ be a sequence of independent
and identically distributed random variables with
\[
\mathbb{P}(\xi_k=-1)=\mathbb{P}(\xi_k=1)=\frac14,
\qquad
\mathbb{P}(\xi_k=0)=\frac12.
\]
For each $s\in\mathbb{Z}_{\geq 0}$, consider the lazy
simple symmetric random walk $(S_m)_{m\geq 0}$
on $\mathbb{Z}$ defined by
\[
S_0=s,\qquad S_m=s+\sum_{k=1}^{m}\xi_k.
\]
Since
\[
\left(\frac{z^{-1}+2+z}{4}\right)^m
=4^{-m}z^{-m}(1+z)^{2m},
\]
the distribution of $S_m-s$ is given by
\[
\mathbb{P}(S_m=s+r)
=4^{-m}\binom{2m}{m+r},\qquad r\in\mathbb{Z},
\]
where we adopt the convention that $\binom{2m}{k}=0$
whenever $k\notin\{0,\ldots,2m\}$.

Define the map $\rho:\mathbb{Z}\to\mathbb{Z}_{\geq 0}$
by
\[
\rho(x)=
\begin{cases}
x, & x\geq 0,\\
-x-1, & x\leq -1,
\end{cases}
\]
and put $X_m=\rho(S_m)$ for every $m\geq 0$.

We claim that $(X_m)_{m\geq 0}$ is a Markov chain
with transition matrix $P$. Indeed, for every $j\geq 1$
and each $x\in\rho^{-1}(\{j\})=\{j,-j-1\}$,
a direct computation yields
\[
\mathbb{P}(\rho(x+\xi_1)=\ell)
=
\begin{cases}
\frac14, & \ell=j-1,\\
\frac12, & \ell=j,\\
\frac14, & \ell=j+1,\\
0, & \text{otherwise}.
\end{cases}
\]
Similarly, for each $x\in\{0,-1\}$,
\[
\mathbb{P}(\rho(x+\xi_1)=\ell)
=
\begin{cases}
\frac34, & \ell=0,\\
\frac14, & \ell=1,\\
0, & \text{otherwise}.
\end{cases}
\]
Consequently, by independence of the increments,
\[
\mathbb{P}(X_{m+1}=\ell\mid S_0,\ldots,S_m)
=P(X_m,\ell).
\]
Taking conditional expectation with respect to
$\sigma(X_0,\ldots,X_m)$ shows that
\[
\mathbb{P}(X_{m+1}=\ell\mid X_0,\ldots,X_m)
=P(X_m,\ell).
\]
This proves the claim.

Since $X_0=s$ and
$\rho^{-1}(\{\ell\})=\{\ell,-\ell-1\}$,
we obtain
\[
\begin{aligned}
P^m(s,\ell)
&=\mathbb{P}(X_m=\ell)\\
&=\mathbb{P}(S_m=\ell)
  +\mathbb{P}(S_m=-\ell-1)\\
&=4^{-m}\left[
\binom{2m}{m+\ell-s}
+\binom{2m}{m-\ell-1-s}
\right]\\
&=4^{-m}\left[
\binom{2m}{m+\ell-s}
+\binom{2m}{m+s+\ell+1}
\right].
\end{aligned}
\]
The last equality follows from the symmetry of
the binomial coefficients.

    Let $p(r) := 4^{-m}\binom{2m}{m + r}$ for $r \in \mathbb{Z}$, with the convention $\binom{2m}{k} = 0$ for $k < 0$ or $k > 2m$. By the symmetry $\binom{2m}{k} = \binom{2m}{2m - k}$, which holds for all $k \in \mathbb{Z}$, we have $p(-r) = p(r)$. Thus, for all $s, l \ge 0$,
    $$P^m(s, l) = p(l - s) + p(-l - 1 - s).$$

    \noindent\textbf{Case 1}: Adjacent rows ($t = s + 1$)

    Fix any $s \ge 0$. By the triangle inequality,
    $$\begin{aligned}
    \sum_{l \ge 0} \bigl\vert{}P^m(s, l) - P^m(s + 1, l)\bigr\vert{} &= \sum_{l \ge 0} \bigl\vert{}\bigl(p(l - s) - p(l - s - 1)\bigr) + \bigl(p(-l - 1 - s) - p(-l - 2 - s)\bigr)\bigr\vert{} \\
    &\le \sum_{l \ge 0} \bigl\vert{}p(l - s) - p(l - s - 1)\bigr\vert{} + \sum_{l \ge 0} \bigl\vert{}p(-l - 1 - s) - p(-l - 2 - s)\bigr\vert{}\\
    &=\sum_{y \in \mathbb{Z}} \bigl\vert{}p(y - s) - p(y - s - 1)\bigr\vert{} \\
    &= \sum_{r \in \mathbb{Z}} \bigl\vert{}p(r) - p(r - 1)\bigr\vert{}.
    \end{aligned}$$

    The sequence $\{p(r)\}_{r \in \mathbb{Z}}$ is supported on $\{-m, \dots, m\}$ and is unimodal, with its maximum attained at $r = 0$:
    \begin{itemize}
        \item[(i)] For $-m \le r \le 0$, we have $p(r) \ge p(r - 1)$, since $\binom{2m}{m+r} \ge \binom{2m}{m+r-1}$ for $0 \le m + r \le m$.
        \item[(ii)] For $1 \le r \le m + 1$, we have $p(r - 1) \ge p(r)$, since $\binom{2m}{m+r-1} \ge \binom{2m}{m+r}$ for $m + 1 \le m + r \le 2m + 1$.
    \end{itemize}

    Therefore, we obtain
    $$\begin{aligned}
    \sum_{r \in \mathbb{Z}} \bigl\vert{}p(r) - p(r - 1)\bigr\vert{} &= \sum_{r = -m}^{0} \bigl(p(r) - p(r - 1)\bigr) + \sum_{r = 1}^{m + 1} \bigl(p(r - 1) - p(r)\bigr) \\
    &= \bigl(p(0) - p(-m - 1)\bigr) + \bigl(p(0) - p(m + 1)\bigr) \\
    &= 2 p(0) = 2 \cdot 4^{-m}\binom{2m}{m},
    \end{aligned}$$
    since $p(-m - 1) = p(m + 1) = 0$.

    \noindent\textbf{Case 2}: General case ($s, t \ge 0$)

    The inequality is trivial when $s = t$, and both sides are symmetric in $s$ and $t$. Thus, we may assume that $s < t$. Writing $P^m(s, l) - P^m(t, l)$ as a telescoping sum and applying the triangle inequality, we obtain (all sums are finite):
    $$\begin{aligned}
    \sum_{l \ge 0} \bigl\vert{}P^m(s, l) - P^m(t, l)\bigr\vert{} &= \sum_{l \ge 0} \left\vert{} \sum_{j = s}^{t - 1} \bigl(P^m(j, l) - P^m(j + 1, l)\bigr) \right\vert{} \\
    &\le \sum_{j = s}^{t - 1} \sum_{l \ge 0} \bigl\vert{}P^m(j, l) - P^m(j + 1, l)\bigr\vert{} \\
    &\le \sum_{j = s}^{t - 1} 2 \cdot 4^{-m}\binom{2m}{m} \\
    &= 2\vert{}s - t\vert{} \cdot 4^{-m}\binom{2m}{m}. \qquad
    \end{aligned}$$

    Finally, to prove the last assertion, let us denote $a_m:=4^{-m}\binom{2m}{m}$.
    Then $a_m=\prod_{k=1}^m\frac{2k-1}{2k}$. Since $(2k-1)(2k+1)=4k^2-1\le(2k)^2$, we have $\frac{(2k-1)^2}{(2k)^2}\le\frac{2k-1}{2k+1}$, and hence
\[
    a_m^2=\prod_{k=1}^m\frac{(2k-1)^2}{(2k)^2}\le\prod_{k=1}^m\frac{2k-1}{2k+1}=\frac{1}{2m+1}.
\]
Thus, $a_m\le 1/\sqrt{2m+1}\to0$, and consequently,
\[
    \sum_{\ell\ge0}\bigl|P^m(s,\ell)-P^m(t,\ell)\bigr|\le\frac{2|s-t|}{\sqrt{2m+1}}\xrightarrow[m\to\infty]{}0.
\]
\end{proof}

We are now in a position to state and prove the main result of this paper.

\begin{theorem}\label{thm:factoriality-infinte-order}
   Let $a,b\in[0,\pi)$ be such that $\frac{a-b}{\pi}\notin\Q$. Then $\kR_{\gfour[a]}\cap\kR_{\gfour[b]}$ is a factor. 
\end{theorem}
\begin{proof}
By Corollary \ref{cor:increasing-intersection}, we have
\[
\kR_{\gfour[a]} \cap \kR_{\gfour[b]}
= \overline{\left(\bigcup_{n\geq 1}\sC_n\right)}^{w.o.t.},
\]
By Lemma \ref{lem:identification of C_n}, for each $n\geq 1$, the map
\[
\Phi_n:\sD_n\longrightarrow\sC_n,\qquad
\Phi_n(x)=U_n(x\otimes 1_{\mn{4}})U_n^*
\]
defines a spatial isomorphism, where $U_n= u_{2n-1}$. Furthermore, by Lemma \ref{lem:embedding_inclusion}, the inclusions $\sD_n\subseteq\sD_{n+1}$ are given by
\[
\iota_n:\sD_n\hookrightarrow\sD_{n+1},\qquad
\iota_n(x)=x\otimes 1_{\mn{4}}.
\]
The isomorphisms $\Phi_n$ are compatible with these inclusions. Indeed, the recursion in Theorem \ref{thm:BG-tower} expresses $u_{2n+1}$ as $(u_{2n-1}\otimes I_4)$ multiplied on the right by unitaries acting only on the last two tensor factors. These commute with $x\otimes I_4\otimes I_4$. Consequently, for every $x\in\sD_n$, we have
\[
\Phi_{n+1}(\iota_n(x))
=\Phi_n(x)\otimes 1_{\mn{4}}.
\]
Consequently, the following diagram commutes:
\[
\begin{array}{ccc}
\sD_n & \xrightarrow{\ \iota_n\ } & \sD_{n+1}\\[4pt]
\downarrow\scriptstyle{\Phi_n} && 
\downarrow\scriptstyle{\Phi_{n+1}}\\[4pt]
\sC_n & \longrightarrow & \sC_{n+1},
\end{array}
\]
where the bottom map is the natural inclusion. It follows that the isomorphisms $\Phi_n$ are trace-preserving and induce a normal $*$-isomorphism between the corresponding von Neumann algebra closures. In particular,
\[
\overline{\left(\bigcup_{n\geq 1}\sC_n\right)}^{w.o.t}
\cong
\overline{\left(\bigcup_{n\geq 1}\sD_n\right)}^{w.o.t.}
=:\sN.
\]
Therefore, determining the center of $\kR_{\gfour[a]} \cap \kR_{\gfour[b]}$ reduces to determining the center of $\sN$.

Let $z \in Z(\sN)$. By the $\sD_n$-bimodularity of the trace-preserving conditional expectation $E_{\sD_n}^{\sN}$, the element $z_n = E_{\sD_n}^{\sN}(z)$ belongs to the center $Z(\sD_n)$. Thus, we can write $z_n$ in terms of the minimal central projections as
$z_n = \sum_{j=0}^n \alpha^{n}_{j} e^{n}_{j}$.
Since conditional expectations are norm-contracting, the coordinate functions are uniformly bounded, that is, $|\alpha^{n}_{j}| \leq \|z\|$ for every level $n$ and every $0\le j\le n$.

Now, for any $m \geq 1$, the compatibility condition gives
\[
\begin{aligned}
z_n &= E_{\sD_n}^{\sN}(z) \\
&= E_{\sD_n}^{\sN}{|_{\sD_{n+m}}} \circ E_{\sD_{n+m}}^{\sN}(z) \\
&= E_{\sD_n}^{\sN}(z_{n+m}).
\end{aligned}
\]
By iteratively applying Lemma \ref{lem:conditional_expectation_centers}, we obtain the following relation between the coordinates at levels $n$ and $n+m$:
\[
 \alpha^{n}_{j}  = \sum_{l=0}^{n+m} P^m(j,l)  \alpha^{n+m}_{l}.
\]
for every $0\le j\le n$.
We may extend $ \alpha^{n+m}_{l} $ by zero for $l>n+m$, since every vertex reachable from $\{0,\ldots,n\}$ in $m$ steps belongs to $\{0,\ldots,n+m\}$.

For any two vertices $0\le i,j\le n$, we have
\[
\begin{aligned}
\left|\alpha^{n}_{i}-\alpha^{n}_{j}\right|
&= \left|\sum_{l\geq 0}
\left(P^m(i,l)-P^m(j,l)\right)
\alpha^{n+m}_{l}\right|\\
&\leq \|z\| \sum_{l\geq 0}
\left|P^m(i,l)-P^m(j,l)\right|.
\end{aligned}
\]
By Theorem \ref{thm:stoca-mat-ineq}, right-hand side converges to $0$ as $m \to \infty$. 
Consequently, $\alpha^{n}_{i} = \alpha^{n}_{j}$ for all $i, 0\le j\le n$, proving that $z_n$ is a scalar multiple of the identity. Since the conditional expectation preserves the normalized trace $\tau$, we obtain $z_n = \tau(z_n)1 = \tau(z)1$. 

Since $E_{\sD_n}(z) \to z$ in $L^2$-norm, we get $z = \tau(z)1$. This proves the center of $\sN$ is trivial, so $\sN$ is a factor. Finally, since $\dim Z(\sD_n) = |L_n| = n+1$ by Lemma \ref{lem:tridiagonal_inclusion}, the finite-dimensional approximations grow unboundedly, proving $\sN$ is infinite-dimensional and therefore a hyperfinite $\mathrm{II}_1$ factor. This completes the proof.
\end{proof}

\begin{theorem}\label{thm:factoriality-4x4}
    Let $a,b\in[0,\pi)$. Then $\kR_{\gfour[a]}\cap\kR_{\gfour[b]}$ is a factor. 
\end{theorem}
\begin{proof}
    Follows from Theorem \ref{thm:factoriality-infinte-order} and Theorem \ref{thm:bakshi-guin}.
\end{proof}

\begin{theorem}\label{prop:index-of-inters}
    Let $a, b \in [0, \pi)$ be given. Then $[\kR: \kR_{\gfour[a]} \cap \kR_{\gfour[b]}] < \infty$ if and only if $\frac{a-b}{\pi} \in \Q$.
\end{theorem}
\begin{proof}
 If $\frac{a-b}{\pi} \in \Q$, then, by \cite[Theorem 3.5 (ii)]{BG-2025}, we have $[\kR: \kR_{\gfour[a]} \cap \kR_{\gfour[b]}] < \infty$. Conversely, suppose that $\frac{a-b}{\pi}\notin \Q$. Then, by \cite[Theorem 3.5 (i)]{BG-2025}, we have $\lambda(\kR, \kR_{\gfour[a]} \cap \kR_{\gfour[b]}) = 0$. Consequently, $[\kR: \kR_{\gfour[a]}\cap \kR_{\gfour[b]}]= \infty$, since a finite-index inclusion of finite factors has strictly positive Pimsner--Popa constant.
\end{proof}

% Requires: \usepackage{amsmath, amssymb, amsthm}
% and \newtheorem{theorem}{Theorem}, \newtheorem{claim}{Claim}

\medskip
The method employed here suggests that similar techniques may be useful for investigating factoriality of intersections of more general classes of subfactors. We intend to pursue this direction elsewhere.

    \section{AI Statement}
    The authors have used large language models (LLMs) to  improve the clarity and presentation of certain arguments in this paper. However, the main ideas and underlying strategies of the proofs are due to the authors. The authors have carefully reviewed all AI-assisted contributions and take full responsibility for the correctness of the arguments and any errors that may remain in the paper.
    
    \section{Acknowledgement}
    The first named author acknowledges the support of the grant ANRF/ECRG/2024/002328/PMS. Sumit Kumar would like to thank the first named author for the opportunity to work at IIT Kanpur under his guidance through project no. SPO/ANRF/MATH/2025271.

	\medskip
	%\nocite{*}
	
	\bibliographystyle{amsalpha} % Also use `amsplain`    
    \bibliography{references}

\end{document}